\documentclass[11pt,reqno]{amsart}
\usepackage[T1]{fontenc}
\usepackage{lmodern,amsmath,amssymb,mathtools,microtype}
\usepackage[a4paper,margin=29mm]{geometry}
\usepackage{tikz}
\usepackage[hidelinks]{hyperref}
\newcommand{\Q}{\mathbb Q}
\newcommand{\C}{\mathbb C}
\newcommand{\Z}{\mathbb Z}
\newcommand{\PP}{\mathbb P}
\newcommand{\GQ}{G_{\Q}}
\newcommand{\qp}{g_{\rm qp}}
\newcommand{\HH}{\mathbb H}
\newcommand{\Kc}{\mathcal K}
\DeclareMathOperator{\Aut}{Aut}
\DeclareMathOperator{\Mon}{Mon}
\DeclareMathOperator{\Gal}{Gal}
\DeclareMathOperator{\core}{core}
\DeclareMathOperator{\lcm}{lcm}
\DeclareMathOperator{\rad}{rad}
\DeclareMathOperator{\Tr}{Tr}
\DeclareMathOperator{\Inn}{Inn}
\newtheorem*{tha}{Theorem A}
\newtheorem*{thb}{Theorem B}
\newtheorem*{thc}{Theorem C}
\newtheorem{lemma}{Lemma}
\newtheorem{proposition}[lemma]{Proposition}
\newtheorem*{cor}{Corollary}
\theoremstyle{remark}
\newtheorem*{remark}{Remark}
\begin{document}
\title[Recovering plane trees]{Recovering plane trees from quasiplatonic curves}
\author{Ernesto Girondo}
\address{Departamento de Matem\'aticas, Universidad Aut\'onoma de Madrid, and
Instituto de Ciencias Matem\'aticas CSIC-UAM-UC3M-UCM}
\date{22 December 2026}
\begin{abstract}
Given a number field $K$, we construct a plane tree $T$ with field of
moduli $K$. Its regular covering is the quotient of a quasiplatonic
curve $X$ by its full automorphism group, and both the covering and
$X$ also have field of moduli $K$. The curve $X$ alone determines $T$
up to interchanging the colours of its vertices. The construction
works simultaneously for any finite set of algebraic numbers stable
under Galois conjugation. Buonerba has recently realized such sets by
quasiplatonic curves of fixed signature. We explain why no fixed signature
suffices for such a realization if one requires the quotient by the full automorphism group
to be the regular covering of a tree. We also show that the field of
moduli of a regular dessin of genus $g>1$ has degree at most
$14(g-1)$, a bound linear in the genus.
\end{abstract}
\maketitle

\section{Introduction}

Through the Galois closure of its Belyi polynomial, a plane tree
determines a regular dessin d'enfant and hence a compact Riemann
surface. How much of the tree can we recover from this surface alone?
We shall see that sometimes we can recover the whole tree, up to the
choice of which vertices to colour black, and that such trees exist
with any prescribed number field as field of moduli.

Gonz\'alez-Diez and Jaikin-Zapirain asked whether every number field
is the field of moduli of a quasiplatonic curve
\cite[Question~33, long version]{GJ}. Buonerba
\cite[Theorem~11.2]{Bu} has recently answered this question
in a particularly strong form. For any given integer $q\geq7$ he can
prescribe the field of moduli of a curve whose full automorphism group
acts with signature $(2,3,q)$. In particular one can take a Hurwitz
curve. His theorem realizes arbitrary finite Galois sets in infinitely
many common genera, with pointed models over the respective fields of
moduli. The curves may even be required to dominate, over
$\overline{\Q}$, any given finite collection of curves.

Our construction, developed independently, is guided by the question
in the first paragraph. If we are to recover the tree from the curve,
we should be able to recognize its regular covering on the curve.
The most natural choice, which we adopt, is the quotient by the full
automorphism group. Can we still prescribe the field of moduli?

Notice that requiring this quotient to come from a tree already
precludes fixing the signature, even before any field is prescribed.
Indeed, the number of edges is the order of the monodromy about the
only face of the tree, and this order does not change on passing to the
regular covering. A given signature thus leaves at most three
possibilities for the number of edges, and hence only finitely many
trees.

Let us make our conventions precise. We write $M(\mathcal D)$ and $M(X)$ for
the fields of moduli of a dessin $\mathcal D$ and a curve $X$, respectively,
that is, the fixed fields in $\overline{\Q}\subset\C$ of the
stabilizers of their isomorphism classes under
$\GQ=\Gal(\overline{\Q}/\Q)$.

A dessin is given by a Belyi pair
$(Y,f)$, where $f:Y\to\PP^1$ is a nonconstant meromorphic function on a compact
Riemann surface, unramified outside $0,1,\infty$ (see Section~\ref{prelim}). We colour the vertices over 0 black and those
over 1 white, and keep the orientation of the surface. An isomorphism
of Belyi pairs $(Y,f)\to(Y',f')$ is a biholomorphism $\chi$ with
$f'\circ\chi=f$ and in particular preserves colours. We also write $M(Y,f)$ for the field of moduli of the dessin given by
$(Y,f)$. Plane trees are
exactly the dessins on the sphere with one face. Their Belyi functions
can be taken to be polynomials. The regular covering $\widetilde{\mathcal D}$
of $\mathcal D$ is the dessin of the Belyi pair $(X,\beta)$, where
$\beta:X\to\PP^1$ is the Galois closure of the covering given by the
Belyi function of $\mathcal D$. The passport of a dessin consists of the three
partitions of its degree given by the local degrees over $0$, $1$ and
$\infty$. Its ordered type is the triple of their least common
multiples.

\begin{tha}
For every number field $K$ there is a plane tree $T$ whose regular
covering $\widetilde T=(X,\beta)$ satisfies
\[
             M(T)=M(\widetilde T)=M(X)=K.
\]
The curve $X$ has genus greater than one and $\beta$ is the quotient
by $\Aut X$, with three distinct ramification orders. Among the
dessins whose regular covering is $(X,\beta)$ itself, $T$ is the
unique one of least degree, and the only tree of any degree. If the
three branch values are allowed to be permuted, the only other tree
whose regular covering is $X\to X/\Aut X$ is $T$ with its colours
interchanged.
\end{tha}

For a quasiplatonic curve $X$, the quotient map $X\to X/\Aut X$ is a
regular dessin, which we call the \emph{maximal dessin} of $X$, as in
\cite[Definition~5.6]{G} (see Section~\ref{prelim}). Theorem~A shows
in particular that the curve $X$ alone determines $T$ up to
interchanging the colours of its vertices, and that both colourings
occur. The last assertion of the theorem concerns the maximal dessin.
We make no assertion about trees arising from quotients by proper
subgroups of $\Aut X$.

\begin{thb}
Let $\Omega\subset\overline{\Q}$ be a finite set of algebraic numbers
stable under $\GQ$. There are infinitely many integers $g$ such that
one can assign to each $\alpha\in\Omega$ a tree $T_\alpha$ as in
Theorem~A, with $X_\alpha$ of genus $g$, so that
$T_{\sigma(\alpha)}\cong T_\alpha^\sigma$ as dessins for every
$\sigma\in\GQ$, while the curves $X_\alpha$ are pairwise
non-isomorphic. As a consequence the regular coverings are also pairwise
non-isomorphic and vary equivariantly,
and the fields of moduli of $T_\alpha$, $\widetilde T_\alpha$ and
$X_\alpha$ all equal $\Q(\alpha)$. The trees have trivial automorphism
group, the same passport and conjugate monodromy groups in the same
symmetric group, and their regular coverings have the same ordered
type.

Moreover, $T_\alpha$ is defined over $\Q(\alpha)$, by a Belyi
polynomial with coefficients in $\Q(\alpha)$, and its regular
covering $(X_\alpha,\beta_\alpha)$ has a model over $\Q(\alpha)$ with
a $\Q(\alpha)$-rational point over a prescribed
$t_0\in\Q\setminus\{0,1\}$.
\end{thb}

These are precisely the finite Galois sets of \cite{Bu}, up to
equivariant isomorphism. Indeed the orbit of a point with open
stabilizer $H$ can be identified with the conjugates of a primitive
element of the fixed field of $H$, as this element has stabilizer
$H$ too. Translating these elements by suitable integers we can
arrange that the resulting sets of conjugates are disjoint.

Theorem~A is the case in which $\Omega$ is the set of conjugates of a
primitive element $\alpha$ of $K$, with $T=T_\alpha$.

Let us point out that prescribing the field of moduli of the tree
alone is quite elementary. For arbitrary dessins Zapponi
\cite[Lemma~1]{Z} uses an elliptic curve with prescribed
$j$-invariant. To obtain a tree one can use instead the initial
polynomial in his proof of Theorem~7 and complete it to a Belyi
polynomial over the same field by Belyi's algorithm, which only
composes with polynomials over $\Q$ (see Section~\ref{construction}).
The point is that the final comparison in that proof only requires that every
isomorphism between the dessins involved fix $\infty$, which is
automatic for polynomials since $\infty$ is then the only pole, and
that the outer function be defined over $\Q$ \cite[Appendix~A, Lemma~16]{Z}.
Proposition~\ref{distinct} below will give this result directly.

The passage to a regular covering can identify different dessins.
For examples where the field of moduli is preserved see
Daire, Kato and Uchino \cite{DKU}. Herrad\'on Cueto \cite{HC}
obtained the field $\Q(\sqrt[3]{2})$ for both a regular dessin and
its curve, and Hidalgo and Quispe \cite{HQ} obtained regular dessins
with field of moduli $\Q(\sqrt[p]{2})$ for odd primes $p$.

Let us indicate how we shall proceed. We choose a polynomial $w$ of
degree five having finite branch values 0 and 1 of orders two and
three. For a suitable generator $a$ of $K$ the tree will be given by
\[
                              Q(a\,w(z)),
\]
where the same polynomial $Q$ over $\Q$ serves for all the conjugates
of $a$. Our main concern will be to recognize the two points $0,a$
on the intermediate sphere once we have taken the regular covering.
We shall do this by looking at the action of the monodromy group on
the simple factors of its unique minimal normal subgroup. In
Buonerba's construction the corresponding task of distinguishing the
curves is accomplished by means of elliptic isogeny classes in the
Jacobian of a common curve \cite[\S\S11.4--11.5]{Bu}.

The paper is organized as follows. In Section~\ref{prelim} we recall
the facts about dessins and triangle groups that we shall need.
In Section~\ref{composition} we study the regular covering of a
composition and give a criterion which will allow us to recognize
the two marks. In Section~\ref{tree} we explain how to recover
the tree from its regular covering and when this covering is the
maximal dessin of its curve. We construct the trees and prove
Theorems~A and~B in Section~\ref{construction}. In Section~\ref{example}
we draw the two Galois conjugate trees obtained for $\Q(\sqrt2)$.
They have only twenty edges each, although the genus of their regular
coverings exceeds twenty-seven million. This leads us to ask how small
the genus can be if we prescribe only the field of moduli, a question
we take up in Section~\ref{genus}, where we prove Theorem~C. We finish
with some questions.

\section{Preliminaries}\label{prelim}

\subsection*{Dessins and triangle groups}
Let $(Y,f)$ be a Belyi pair. We recall that the existence of such a function
characterizes the surfaces which can be defined over a number field
\cite{Bel,GG}. The inverse image $\mathcal D=f^{-1}([0,1])$ is a bipartite
graph embedded in $Y$, the dessin of $(Y,f)$. The components of its
complement are open discs, each containing just one pole of $f$.
Conversely, the embedded graph with its colouring and orientation
determines $(Y,f)$ up to isomorphism \cite[Chapter~4]{GG}, \cite{JW}.

Number the $d$ edges of $\mathcal D$. Turning anticlockwise around the black
and white vertices gives two permutations $x_0,x_1$ of the edges, and
$x_\infty=(x_0x_1)^{-1}$ describes the rotation around the faces, so
that $x_0x_1x_\infty=1$. These three permutations have orders
$l_0,l_1,l_\infty$, say. In particular, if $\mathcal D$ is a tree, $f$ can be
taken to be a polynomial, a \emph{Shabat polynomial} (see \cite{SZ,LZ}). Thus $x_\infty$ is a single cycle and $l_\infty=d$. The
group $G=\langle x_0,x_1\rangle$ is the monodromy group of $f$.

Suppose that $1/l_0+1/l_1+1/l_\infty<1$, as will be the case
for the trees we construct. Consider the Fuchsian triangle group
\[
 \Delta=\Delta(l_0,l_1,l_\infty)=
 \langle \delta_0,\delta_1,\delta_\infty\mid
 \delta_0^{l_0}=\delta_1^{l_1}=\delta_\infty^{l_\infty}
 =\delta_0\delta_1\delta_\infty=1\rangle .
\]
Under the epimorphism $\theta:\Delta\to G$ taking $\delta_i$ to $x_i$
for $i=0,1,\infty$, let $\Lambda$ be the inverse image of the
stabilizer of an edge and put $\Gamma=\ker\theta$. Then
$\Gamma=\core_\Delta\Lambda$, the largest normal subgroup of $\Delta$
contained in $\Lambda$. It is torsion free, since every elliptic
element of $\Delta$ is conjugate to a power of one of the $\delta_i$
and $\theta$ preserves their orders. We have
\[
 X=\HH/\Gamma\longrightarrow Y=\HH/\Lambda
      \xrightarrow{\ f\ }\HH/\Delta\simeq\PP^1 .
\]
Here and below we take the underlying Riemann surface of an
orbifold quotient. In particular $\Lambda$ may have torsion, and
$Y$ may well be the sphere. The composite map
$X\to\HH/\Delta\simeq\PP^1$ is the regular covering $\beta$ of $\mathcal D$.
It has the same orders $l_0,l_1,l_\infty$ as $\mathcal D$, and automorphism
group $\Delta/\Gamma\simeq G$. The dessin itself is regular precisely
when $\Lambda=\Gamma$ \cite[Theorems~4.40 and~4.43]{GG}.

\subsection*{The maximal dessin}
A compact Riemann surface $X$ of genus greater than one is called
quasiplatonic if it admits a regular dessin, or equivalently if a
surface group $\Gamma$ uniformizing $X$ is normal in a triangle
group \cite{W,G}. The full automorphism group of $X$ is
$N(\Gamma)/\Gamma$, where $N(\Gamma)$ denotes the normalizer of
$\Gamma$ in $\mathrm{PSL}_2(\mathbb R)$. It contains the automorphism
group $\Delta/\Gamma$ of the regular dessin, and $\beta$ is the
quotient by $\Aut X$ exactly when $\Delta=N(\Gamma)$. Since
$N(\Gamma)$ is again a triangle group \cite{Si}, the quotient
$X\to X/\Aut X$ is always a regular dessin, the maximal dessin of $X$.
It is intrinsic to $X$, whereas identifying its three branch values
with $0,1,\infty$ involves a choice. We shall keep track of this
choice even when the periods are pairwise distinct.

For later use notice that the dessins whose regular covering is
$(X,\beta)$ correspond to the $\Delta$-conjugacy classes of subgroups
$\Lambda$ with $\Gamma\leq\Lambda\leq\Delta$ and
$\core_\Delta\Lambda=\Gamma$. Equivalently, they correspond to the
faithful transitive permutation representations of $\Delta/\Gamma$,
up to relabelling, composed with the quotient map
$\Delta\to\Delta/\Gamma$. This quotient map is part of the data. The
abstract group $\Delta/\Gamma$ alone does not determine the dessins.

\section{The regular covering of a composition}\label{composition}

Let us consider two nonconstant maps of compact Riemann surfaces
\[
                     X_0\xrightarrow{h}Y\xrightarrow{Q}Z .
\] Our aim is to describe
the regular covering of the composition $Q\circ h$ in terms of $Q$ and
$h$, and to see how much of the two factors can be read off from it.
Let $Z^\circ$ be the complement in $Z$ of the branch values of
$Q\circ h$, and put $Y^\circ=Q^{-1}(Z^\circ)$ and
$X_0^\circ=h^{-1}(Y^\circ)$. We fix a base point $z_0\in Z^\circ$ and
write $\Pi=\pi_1(Z^\circ,z_0)$. This group acts on the fibre of
$Q\circ h$ over $z_0$, and the fibre splits into the $m=\deg Q$
blocks $h^{-1}(y)$, $y\in Q^{-1}(z_0)$, which are permuted by the
action. Choose $y_0\in Q^{-1}(z_0)$ and let $H\leq\Pi$ be its
stabilizer, that is, the stabilizer of the block $h^{-1}(y_0)$. It
corresponds to the covering $Y^\circ\to Z^\circ$. The subgroup
\[
 N=\core_\Pi H=\bigcap_{g\in\Pi}gHg^{-1}
\]
is then the kernel of the action of $\Pi$ on the set of blocks, that
is, on $Q^{-1}(z_0)$, and it corresponds to the Galois closure of $Q$.
Via $Q$ we identify $H$ with $\pi_1(Y^\circ,y_0)$.
It acts on the block $h^{-1}(y_0)$, and we
write $\rho:H\to S$ for this action. Since $Y^\circ$ is obtained from
$Y$ by removing the branch values of $h$, together with some points
over which $h$ is unramified, the image $S$ of $\rho$ is just the
monodromy group of $h$. Finally we put
\[
 L=N\cap\ker\rho .
\]
Let us relate this notation to that of Section~\ref{prelim}.
When $Q\circ h$ is a Belyi function with three branch values,
$\Pi$ is generated by loops $\gamma_0,\gamma_1,\gamma_\infty$
around them with $\gamma_0\gamma_1\gamma_\infty=1$. If the orders
$l_i$ of their images satisfy $\sum_i1/l_i<1$, imposing the
relations $\gamma_i^{l_i}=1$ gives $\Delta$. Since these powers
act trivially on the whole fibre, $H,N,L$ are inverse images of
subgroups of $\Delta$. Working with $\Pi$ has the advantage that
we need no restriction on the base or on the number of branch values.

The group-theoretic part of the following lemma is a special case
of results of K\"onig, Neftin and Rosenberg \cite[Lemma~2.3 and
Proposition~3.3]{KNR}. We give the argument in order to see which
coverings can be recovered.

\begin{lemma}\label{recovery}
Suppose that $S$ is nonabelian simple, $\rho(N)\ne1$ and
$N_\Pi(L)=H$. Then
\[
       \Mon(Q\circ h)=S\wr\Mon(Q)
\]
in its imprimitive action. Moreover, the regular covering of
$Q\circ h$, given with its map to $Z$, determines up to isomorphism
over $Z$ the tower $X_h\to Y\to Z$ formed by $Q:Y\to Z$ and the
regular covering $X_h\to Y$ of $h$. It does not determine $h$ itself
in general.
\end{lemma}

Recall that the wreath product $S\wr\Mon(Q)=S^m\rtimes\Mon(Q)$ is the
semidirect product in which $\Mon(Q)$ permutes the $m$ factors as it
permutes the points of $Q^{-1}(z_0)$. In its imprimitive action on the
fibre of $Q\circ h$ the base group $S^m$ acts on each block separately,
while $\Mon(Q)$ permutes the blocks. The last assertion of the lemma can be seen by
taking $Q$ to be the identity. The two maps in the example at the
beginning of Section~\ref{tree} have simple nonabelian monodromy
group and the same regular covering.

\begin{proof}
We write $\Kc$ for the kernel of the action of $\Pi$ on the whole
fibre of $Q\circ h$, so that $\Pi/\Kc\cong\Mon(Q\circ h)$. The conjugates of $\ker\rho$ are the pointwise
stabilizers of the blocks. Their intersection is therefore $\Kc$,
and since $\Kc\leq N$ we have
\[
 \Kc=\core_\Pi(\ker\rho)=\core_\Pi L .
\]
Now, $N$ is normal in $\Pi$, and therefore $\rho(N)$ is a normal
subgroup of $S$, nontrivial by hypothesis. As $S$ is simple, it
follows that $\rho(N)=S$, and hence $N/L\simeq S$.

The hypothesis $N_\Pi(L)=H$ means that $L$ has exactly $m$ distinct
conjugates $L_1,\dots,L_m$, one for each block. In fact $L_i$ is the
kernel of the action of $N$ on the $i$-th block, and we number the
blocks so that $h^{-1}(y_0)$ is the first one and $L_1=L$. Each $L_i$
is normal in $N$ with $N/L_i\simeq S$, and $\bigcap_iL_i=\Kc$, so that
we have an injection
\[
                      N/\Kc\longrightarrow\prod_i N/L_i .
\]
We claim that it is onto. To see this, fix $i$. For $j\ne i$ the
subgroups $L_i$ and $L_j$ are distinct maximal normal subgroups of
$N$, so $L_iL_j=N$ and $L_j$ maps onto $N/L_i$. The same is true
of $\bigcap_{j\ne i} L_j$. Indeed, if two normal subgroups $N',N''$
map onto $S$, so does $[N',N'']\le N'\cap N''$, since $[S,S]=S$.
Induction gives the assertion (for $m=1$ the intersection is $N$).
Its image in the product is trivial in all positions other than
$i$, so we obtain each factor separately.

To identify the action, choose paths in $Y^\circ$ from $y_0$ to
the points of $Q^{-1}(z_0)$. Lifting them by $h$ identifies each
block with the first one. A loop in $Z^\circ$ permutes the blocks
as prescribed by $\Mon(Q)$. Preceding each of its lifts by the
chosen path to its initial point and following it by the reverse
path from its endpoint gives a loop at $y_0$. Thus the action
between the two blocks, in these identifications, belongs to $S$.
This embeds $\Pi/\Kc$ in $S\wr\Mon(Q)$. As $\Pi/N\simeq\Mon(Q)$
and $N/\Kc\simeq S^m$, the two groups have the same order. This
proves the first assertion.

For the second assertion we need to recognize $N/\Kc$ and its factors
inside the abstract group $\Pi/\Kc$. Note first that the $i$-th factor
of $N/\Kc$ is the subgroup acting trivially on every block except the
$i$-th, so that conjugation by $\Pi/\Kc$ permutes the factors just as
it permutes the blocks. Let $W$ be a nontrivial normal subgroup of
$N/\Kc\simeq S^m$, and let $x\in W$ have nontrivial $i$-th component.
Since $S$ has trivial centre, there is $g$ in the $i$-th factor $S_i$
with $[x,g]\ne1$, and then $[x,g]$ lies in $W\cap S_i$, which is
therefore a nontrivial normal subgroup of $S_i$, and hence equal to
$S_i$. If moreover $W$ is normal in $\Pi/\Kc$, it contains every
factor, since $\Pi/\Kc$ permutes the factors transitively. This shows
that $N/\Kc$ is a minimal normal subgroup of $\Pi/\Kc$. Now, an element
of $\Pi/\Kc$ centralizing $N/\Kc$ fixes every factor, hence every
block, so it lies in $N/\Kc$. There it is central, and the centre of
$N/\Kc\simeq S^m$ is trivial. Thus $N/\Kc$ has trivial centralizer in
$\Pi/\Kc$, and it follows that $\Pi/\Kc$ has no other minimal normal
subgroup, since two distinct minimal normal subgroups intersect
trivially and hence centralize each other.

Now the regular covering, given with its map to $Z$, determines
$\Kc$ and the epimorphism $\Pi\to\Pi/\Kc$. We can recognize $N/\Kc$
as the unique minimal normal subgroup, and the factors $S_i$ as
the minimal normal subgroups of $N/\Kc$. Choose one, say $S_1$.
The inverse images in $\Pi$ of its normalizer and centralizer are,
respectively,
\[
                         H\quad\hbox{and}\quad\ker\rho .
\]
Indeed, normalizing $S_1$ amounts to preserving the first block.
On this block $S_1$ induces the whole group $S$, faithfully, and
$H$ acts by $\rho$. Thus an element of $H$ centralizes $S_1$ if
and only if its image by $\rho$ belongs to the centre of $S$,
which is trivial.

Choosing another factor conjugates the two subgroups simultaneously.
Hence we recover $Y^\circ\to Z^\circ$ and, over $Y^\circ$, the
regular covering corresponding to $\ker\rho\le H$. Completing at
the punctures gives $X_h\to Y\to Z$, as required.
\end{proof}
\subsection*{Two marked points}
In our application $Y=Z=\PP^1$ and $h$ has branch values
$u,v,\infty$. We call $u,v$ the marks. By the ordered type
$(r,s,t)$ we mean the orders of the monodromy of $h$ around these
three points, or equivalently the indices of its regular covering
over them. We give the criterion for rational $Q$ since we shall
need this generality in Section~\ref{genus}.

\begin{proposition}\label{marks}
Let $h:X_0\to Y=\PP^1$ have branch values $u,v,\infty$, ordered type
$(r,s,t)$ and nonabelian simple monodromy group $S$, and let
$Q:Y\to Z=\PP^1$ be a rational function. Suppose that neither mark
lies in $Q^{-1}(Q(\infty))$, and that the local degree of $Q$ at every
point of this fibre other than $\infty$ divides the local degree at $\infty$ and is
less than $t$. This is automatic if $Q$ is a polynomial. If $r=s$,
suppose also that $Q(u+v-x)\ne Q(x)$ as rational functions of $x$.
Then $\rho(N)\ne1$ and $N_\Pi(L)=H$, so the hypotheses of
Lemma~\ref{recovery} hold.
\end{proposition}

\begin{proof}
Note first that $\max(r,s)\geq3$. In fact, the monodromy elements of
$h$ around $u$ and $v$ generate $S$, since their product is the
inverse of the monodromy around $\infty$, and two involutions generate
a dihedral group, which is not nonabelian simple.

We begin by showing that $\rho(N)\ne1$. Let $j_\infty$ be the local degree of
$Q$ at $\infty$. Since the local degrees of $Q$ at the other points of
$Q^{-1}(Q(\infty))$ divide $j_\infty$, the monodromy of $Q$ around
$Q(\infty)$ has order $j_\infty$. Choose a path in $Y^\circ$ from $y_0$ to a
point sufficiently close to $\infty$. Follow its projection by a
small positive circuit of $Q(\infty)$ and return along the projected
path in reverse. For the resulting loop $\gamma$ we have
$\gamma^{j_\infty}\in N$, and it is this power that lifts from
$y_0$ to a single turn about $\infty$, up to the path to and from
the small circle. It follows that $\rho(\gamma^{j_\infty})$
is the monodromy of $h$ around $\infty$, which has order $t>1$, and
we see that $\rho(N)\ne1$.

We now turn to the normalizer. Since $L$ is normal in $H$, we have
$H\leq J=N_\Pi(L)$, and we must show that $J=H$. Suppose, on the
contrary, that $J\ne H$. The covering corresponding to $J$ gives then
a factorization $Q=\mu\circ\lambda$ with $k=\deg\lambda=[J:H]>1$, and
the intermediate surface is a sphere by Riemann--Hurwitz, since
$Y=\PP^1$ maps onto it. As $J$ normalizes $N$ and $L$, conjugation
gives a homomorphism $J\to\Aut(N/L)$. Now $\rho$ maps $N$ onto $S$
with kernel $L$, and we identify $N/L$ with $S$ accordingly. For
$g\in H$ the automorphism induced by $g$ is then conjugation by
$\rho(g)$. (Recall that $S\simeq\Inn S$, the group of inner
automorphisms, since $S$ has trivial centre.) For a puncture $y$ of
the intermediate sphere let $d_y$ be the order in $\Aut S$ of the
image of a small loop about $y$. At a point of $Y$ of local degree $j$
for $\lambda$ over $y$, a small loop projects, up to conjugacy in
$J$, to the $j$-th power of the loop about $y$, so that its image has order
\begin{equation}\label{local}
                         d_y/\gcd(d_y,j).
\end{equation}
On the other hand this is the order of the monodromy of $h$ around
that point, so it equals $r,s,t$ at $u,v,\infty$ and one at every other
point.

We first look at the fibre of $\lambda$ through $\infty$. Put
$y=\lambda(\infty)$, so that $t\mid d_y$ by \eqref{local}. We
claim that no other point $p$ lies over $y$. In fact, such a point
lies in $Q^{-1}(Q(\infty))$ and differs from $\infty$, so by hypothesis
it is not a mark, and hence not a branch value of $h$. By \eqref{local} its local degree $j$ for $\lambda$ is then divisible by $d_y$,
and its local degree for $Q$ is at least $j\geq d_y\geq t$, contrary to
the hypothesis. Thus $\lambda^{-1}(y)=\{\infty\}$, and choosing the
coordinate on the intermediate sphere so that $y=\infty$ we may assume
that $\lambda$ is a polynomial. By Riemann--Hurwitz its finite
ramification, that is, the sum of $j-1$ over the finite points of local
degree $j$, equals $k-1$. We shall reach a contradiction by looking at
the fibres through the marks, and we distinguish two cases.

\emph{Case 1. The marks lie in different fibres of $\lambda$.} Let
$y_u=\lambda(u)$. The points of $\lambda^{-1}(y_u)$ other than $u$ are
finite and differ from $u$ and $v$, so they are not branch values of
$h$, and by \eqref{local} their local degrees are divisible by
$d_{y_u}$. Moreover $r\mid d_{y_u}$. Therefore this fibre has at most
$1+(k-1)/r$ points, and it contributes at least $(k-1)(1-1/r)$ to the
finite ramification $k-1$ of $\lambda$. In the same way the fibre
through $v$ contributes at least $(k-1)(1-1/s)$. Since $1/r+1/s<1$
(recall that $\max(r,s)\geq3$), the two fibres together contribute more
than $k-1$, which is impossible.

\emph{Case 2. Both marks lie in the same fibre $\lambda^{-1}(y')$.}
The other points of this fibre are not branch values of $h$, so their
local degrees are divisible by $d_{y'}$, which is a multiple of $r$ and
of $s$. Hence the fibre has at most $2+(k-2)/\max(r,s)$ points, and
it contributes at least $k-2-(k-2)/\max(r,s)$ to the finite
ramification. Now, there must be another finite puncture $y''$ with
$d_{y''}>1$, since otherwise the image of $J$ in $\Aut S$, which is
generated by the images of small loops about the finite punctures,
would be cyclic, whereas it contains the image $\Inn S$ of $H$. The
fibre over $y''$ contains no branch value of $h$, so all its local
degrees are divisible by $d_{y''}\geq2$. It has at most $k/2$ points,
and it contributes at least $k/2$. Adding up, we obtain
\[
     k-1\geq k-2-\frac{k-2}{\max(r,s)}+\frac k2,\qquad\text{that is,}
     \qquad \frac k2\leq 1+\frac{k-2}{\max(r,s)}.
\]
Since $\max(r,s)\geq3$, this forces $k=2$. But then both marks are
simple points of their fibre, so that $r=d_{y'}=s$ by \eqref{local}, and $\lambda(u+v-x)=\lambda(x)$, since
$\lambda(x)-\lambda(u)$ is a constant multiple of $(x-u)(x-v)$. This gives $Q(u+v-x)=Q(x)$, contrary to
our assumption, and the proof is complete.
\end{proof}

We remark that Proposition~\ref{marks} does not require $Q$ to be
indecomposable, that is, not a composite of two rational functions of
degree at least $2$. K\"onig, Neftin and Rosenberg
\cite[Corollary~4.4]{KNR} give a criterion of this kind for polynomials
under an assumption on the decompositions of $Q$. In our situation it
is the ramification of $h$ at the two marks that prevents $N_\Pi(L)$
from being larger than $H$.
\section{Recognizing the tree}\label{tree}

A dessin is not determined by its regular covering, even if we know
its degree. For instance, let $X$ be the Klein quartic, with its regular dessin of type
$(2,3,7)$ and automorphism group $\mathrm{PSL}(2,7)$. This group has two
conjugacy classes of subgroups of index seven, both isomorphic to
$\mathfrak S_4$, which are interchanged by an outer automorphism but are
not conjugate in $\mathrm{PSL}(2,7)$. These subgroups have trivial
core, since $\mathrm{PSL}(2,7)$ is simple, and so, by
Section~\ref{prelim}, the corresponding quotients of $X$ are two
nonisomorphic dessins of degree seven with the same regular covering.
We shall see now that for the monodromy groups arising in our
construction this cannot happen in least degree.
\begin{proposition}\label{minimum}
Let $G=A_5\wr P$, where $P$ is a transitive permutation group of
degree $m$. Up to equivalence the natural imprimitive action on $5m$
letters, in which each factor of the base group $A_5^m$ acts naturally
on its own block of five letters, is the only faithful action of $G$
of least degree. Its centralizer in the symmetric group is trivial.
\end{proposition}

\begin{proof}
For the base group the result on least degree follows from Easdown
and Praeger \cite[Theorem~3.1 and the remark after it]{EP}. Let us
give a direct proof which will also describe the case of equality.

We restrict a faithful action to the base group $A_5^m$, and let
$O$ be an orbit on which exactly $q$ factors act nontrivially. We claim
that $|O|\geq5q$, with strict inequality if $q>1$, and we argue by
induction on $q$. For $q=0$ the orbit is a single letter, and for
$q=1$ the claim holds because $A_5$ has no proper subgroup of index
less than five.

Let now $q>1$ and fix one of the $q$ factors. Since it is normal in
the base group and acts nontrivially, its orbits on $O$ form a system
of blocks, all of the same size $b\geq5$, which the base group permutes
transitively. Let $j$ be the number of the remaining factors that act
nontrivially on the set of blocks. By induction there are at least
$5j$ blocks if $j>0$. The other $k=q-1-j$ factors fix every block, and
each of them acts nontrivially on every block, since the base group
normalizes it and is transitive on the blocks, so that if it were
trivial on one block it would be trivial on all. Their product,
isomorphic to $A_5^k$, acts faithfully on each block, because
a nontrivial normal subgroup of $A_5^k$ contains a factor (as we saw in
the proof of Lemma~\ref{recovery}). Moreover this product centralizes
the fixed factor, which is transitive on each block, so it acts freely
there and $b\geq60^k$. Putting all this together we obtain
\[
                |O|\geq\max(1,5j)\cdot\max(5,60^k),
\]
which exceeds $5q=5(1+j+k)$ when $q>1$, as claimed.

Now, since the action is faithful, every factor acts nontrivially on
some orbit, and summing over the orbits we find that the degree is at
least $5m$. In degree $5m$ equality must hold throughout. Every factor
acts nontrivially on exactly one orbit, and every orbit on which $q$
factors act nontrivially has exactly $5q$ letters, so that $q=1$. It
follows that there are no fixed points, and that each factor acts on
exactly one orbit, of five letters, and trivially on the others.

The action of a factor on its orbit is equivalent to the natural
action of $A_5$. To see this, note that a letter stabilizer has order
twelve, and that every subgroup of order twelve of $A_5$ fixes a letter
in the natural action, since otherwise its orbits there would have
lengths two and three, and it would lie in
$(\mathfrak S_2\times\mathfrak S_3)\cap A_5$, which has order six. A
letter stabilizer is thus the stabilizer of a letter in the natural
action, and it follows that every faithful action of the base group of
degree $5m$ is equivalent to the natural one.

Next we see that the centralizer of the base group in the symmetric
group is trivial. It preserves every orbit, since the kernels of the
base group on different orbits are different. On each orbit an element
of the centralizer maps every letter to a letter with the same
stabilizer, and in $A_5$ a letter stabilizer fixes no other letter, so
the element acts trivially.

Finally, take two faithful actions of $G$ of degree $5m$. After
conjugation we may assume that they agree on the base group. For
$g\in G$ the two permutations representing $g$ induce the same
conjugation on the image of the base group, so they differ by an
element of its centralizer, and therefore they coincide. The
centralizer of $G$ is trivial because $G$ contains the base group.
\end{proof}

Combined with the description in Section~\ref{prelim}, this proves that
the dessin of least degree is unique whenever the group of its regular
covering is of the form $A_5\wr P$, with $P$ a transitive permutation
group, as in Proposition~\ref{minimum}. Its automorphism group is
moreover trivial, since it is isomorphic to the centralizer of the
monodromy group in the symmetric group \cite[Theorem~4.40]{GG}.

\subsection*{Which branch value corresponds to the face?}
There is still a small difficulty. After a permutation of the branch
values one of the other orders could be \emph{larger} than $5m$, and
uniqueness in degree $5m$ alone would not rule out a tree of that
larger degree. The following lemma deals with this possibility.
\begin{lemma}\label{face}
In the situation of Lemma~\ref{recovery}, suppose that over a branch
value $z_1$ of $Q\circ h$ there is some $y\in Q^{-1}(z_1)$ which is not
a branch value of $h$. Then the monodromy of a simple loop around
$z_1$, which is well defined up to conjugacy, does not act as a cycle
through all the points in any faithful permutation representation of
the monodromy group of $Q\circ h$.
\end{lemma}

\begin{proof}
Let $x\in\Mon(Q\circ h)$ be the monodromy of such a loop, and let $j$
be the local degree of $Q$ at $y$. The cycle corresponding to $y$ in
the action of $x$ on $Q^{-1}(z_0)$ has length $j$. Consider the
first of the $j$ blocks permuted by this cycle. The $j$-th power
of the loop lifts to a loop going once around $y$, up to conjugacy.
Since $h$ is unramified over $y$, $x^j$ fixes this block pointwise. Let $S_1$
be the simple factor of $N/\Kc\simeq S^m$ supported on this block, as
in the proof of Lemma~\ref{recovery}. We claim that, as $g$ runs
through $S_1$, the elements
\[
                        c(g)=\prod_{i=0}^{j-1}x^igx^{-i}
\]
form a subgroup isomorphic to $S_1$ which centralizes $x$. In fact,
$x^igx^{-i}$ lies in the factor supported on the image of the first
block under $x^i$. These $j$ factors have disjoint supports and
hence commute, and the projection on the first block recovers $g$.
Moreover $x\,c(g)\,x^{-1}=c(g)$, since conjugation by $x$ permutes the
$j$ factors cyclically and $x^jgx^{-j}=g$, the element $x^j$ acting
trivially on the support of $g$. The centralizer of $x$ in
$\Mon(Q\circ h)$ contains thus a nonabelian group. Now, a faithful
permutation representation embeds this centralizer in the centralizer
of the image of $x$ in the symmetric group, whereas the centralizer of
a cycle through all the points is cyclic, generated by the cycle. This
proves the lemma.
\end{proof}

\subsection*{Passing to the surface}
In order to apply the preceding results to the curve itself, we need
the regular covering to be the quotient by the full automorphism group.
We achieve this by composing with a suitable polynomial. Let $f$ be a
Belyi function with orders $l_0,l_1,l_\infty$ at $0,1,\infty$, where
$l_1\geq2$, and for an integer $e\geq5$ put
\[
            \eta_e(t)=t^{e-1}(e-(e-1)t).
\]
Since $\eta'_e(t)=e(e-1)t^{e-2}(1-t)$ and $\eta_e$ fixes $0,1,\infty$,
the orders of $\eta_e\circ f$ are
\begin{equation}\label{orders}
                       (e-1)l_0,\qquad 2l_1,\qquad e\, l_\infty .
\end{equation}
Note that they are all at least four. Each equality between two of
these numbers excludes at most one value of $e$, so that one of
$5,6,7,8$ will do to make them pairwise distinct.

Recall now that a triangle group with three distinct periods, all of
them at least four, is maximal. In fact, any proper inclusion in
another triangle group would begin, up to permutation of the periods,
with one of the eight inclusions of \cite[Proposition~3.2 and
Table~1]{G}, and none of the smaller groups in that table has these
periods. This is the part of Singerman's list \cite{Si} that we shall
need. We can also see directly why a Fuchsian group containing a
triangle group with finite index is again a triangle group. Consider
the map of degree $k$ between the quotient surfaces. The second
surface is a sphere, since it is the image of a sphere, and over its
$q$ cone points all local degrees are at least two except possibly at
the three cone points upstairs. Riemann--Hurwitz gives then
$2k-2\geq(qk-3)/2$, and hence $q\leq3$. Hyperbolicity gives equality,
since a Fuchsian group with quotient the sphere has at least three cone
points.

It follows that the regular covering of $\eta_e\circ f$, with $e$ so
chosen, is the quotient by the full automorphism group of its surface.
The reason is that the normalizer of the surface group is a Fuchsian
group containing the triangle group with periods \eqref{orders}, with
finite index since the automorphism group of the surface is finite,
and it must therefore coincide with it. Of course the same conclusion
holds whenever the three orders already satisfy the above conditions,
without composing with $\eta_e$.
\section{Construction of the trees}\label{construction}

The building block of our trees is the polynomial
\[
 w(z)=\frac{z(3z^2-10z+15)^2}{64},\qquad
 w'(z)=\frac{15}{64}(z-1)^2(3z^2-10z+15).
\]
Since $w(1)=1$, its passport is $(2^2 1,3\,1^2,5)$. Its monodromy group
is contained in $A_5$, since these cycle types are even, and has
order divisible by 30, so that it is $A_5$ itself, which has no
subgroup of order 30. For $a\neq0$ we write $h_a(z)=a\,w(z)$, a
polynomial with branch values $0,a,\infty$ and orders $2,3,5$. The
following lemma shows that the number $a$ can be recovered from the
regular covering of $Q\circ h_a$, under rather mild conditions on $Q$.
\begin{lemma}\label{comparison}
Let $F$ be a monic polynomial of degree $n\geq2$ whose coefficient of
$t^{n-1}$ is nonzero, let $R$ be a nonconstant rational function, and
put $Q=R\circ F$. For $a\neq0$ let $f_a=Q\circ h_a=Q(a\,w)$. Suppose
that $Q$ satisfies the hypotheses of Proposition~\ref{marks} for the
map $h_a$, which has type $(2,3,5)$ at the marks $0,a$ and at $\infty$.
This is automatic if $Q$ is a polynomial. If $b\neq0$ satisfies the
same conditions and the regular coverings of $f_a$ and $f_b$ are
isomorphic over the base, then $a=b$.
\end{lemma}

\begin{proof}
By Proposition~\ref{marks}, Lemma~\ref{recovery} applies to $f_a$ and
to $f_b$. Now an isomorphism of their regular coverings over the base
induces an isomorphism of the towers of Lemma~\ref{recovery}, that is,
an automorphism $\lambda$ of the intermediate sphere $\PP^1$ with
$Q\circ\lambda=Q$, lifting to an isomorphism between the regular
coverings of $h_a$ and $h_b$. Then $\lambda$ carries the branch values
$0,a,\infty$ of the regular covering of $h_a$ to those of $h_b$,
preserving their ramification indices, and since these are $2,3,5$,
$\lambda$ fixes $0$ and $\infty$ and takes $a$ to $b$. Therefore
$\lambda(t)=ct$ with $c=b/a$, and $Q(ct)=Q(t)$.

It remains to see that this identity forces $c=1$. Replacing $R$ by
$R-R(\infty)$ and $Q$ by $Q-R(\infty)$
when $R(\infty)$ is finite does not affect the identity,
so we may assume that the Laurent expansion of $R$ at infinity begins
with $C\,t^q$, where $C\ne0$ and $q\ne0$. Write
$F(t)=t^n-s_1t^{n-1}+O(t^{n-2})$, with $s_1\neq0$. Since $n\geq2$, the
term $O(F(t)^{-1})$ is $O(t^{-2})$, and we obtain
\[
         Q(t)=R(F(t))=C\,t^{nq}\bigl(1-q s_1/t+O(t^{-2})\bigr).
\]
Comparing the coefficients of $t^{nq}$ and of $t^{nq-1}$ in
$Q(ct)=Q(t)$, and recalling that $q s_1\neq0$, we find
$c^{nq}=c^{nq-1}=1$, so that $c=c^{nq}/c^{nq-1}=1$, that is, $a=b$.
\end{proof}

\subsection*{A common polynomial for all the trees}
Let us return to Theorem~B. We may suppose $\Omega$ nonempty,
and if it consists of a single element we adjoin a rational
point different from it, to be discarded at the end. Translating by an integer
$c_0$ we may arrange that $A=c_0+\Omega$ does not contain $0$
and that the sum of its elements is nonzero. Indeed, only
finitely many integers have to be avoided. Thus
\[
                     F(t)=\prod_{a\in A}(t-a)
\]
is a monic polynomial over $\Q$ of degree $n\geq2$ whose coefficient
of $t^{n-1}$ is nonzero, as required in Lemma~\ref{comparison}.

We want now a polynomial $R$ over $\Q$ taking $0$, $F(0)$ and the
finite critical values of $F$ into $\{0,1\}$, and with all its finite
critical values in the same set. We obtain it by Belyi's classical
construction \cite{Bel}, which we recall here since we shall use it
again in Section~\ref{genus}. Let $\mathcal E$ be the set consisting of
$0$, $F(0)$ and the finite critical values of $F$, a Galois stable set
since $F$ has rational coefficients. If the set is not contained in $\Q$, the monic polynomial whose roots
are the nonrational elements of $\mathcal E$, each taken once, has then
rational coefficients, and we replace $\mathcal E$ by its image under
this polynomial together with the finite critical values of the
polynomial. The new set is again Galois stable, and it has fewer
nonrational elements, since the nonrational elements are sent to $0$,
rational numbers are sent to rational numbers, and a polynomial has
fewer finite critical values than its degree. Repeating the process, we
arrive at a set of rational points. We then send the extremes to $0$
and $1$ by an affine map over $\Q$ (a singleton may be sent to $0$),
and for an interior point $k/(k+\ell)$, with $k,\ell$ positive
integers, we apply
\begin{equation}\label{psi}
 \psi_{k,\ell}(t)=\frac{(k+\ell)^{k+\ell}}{k^k\ell^\ell}\,t^k(1-t)^\ell .
\end{equation}
This polynomial carries $[0,1]$ into itself, sends $0$ and $1$ to $0$
and $k/(k+\ell)$ to $1$, and has no finite critical
values outside $\{0,1\}$. Thus the set becomes strictly smaller,
since $0$ and $1$ have the same image and both new endpoints are
already images of points of the set. Repeating this operation as
long as there is an interior point gives the required composite $R$.

Put $Q_0=R\circ F$. Since $F(a)=0$ for every $a\in A$, $Q_0$ sends
both finite branch values $0,a$ of $h_a$ into $\{0,1\}$, and its own
finite critical values lie in this set. Thus the functions
$Q_0(a\,w)$ are Belyi polynomials. It turns out that they
all have the same passport. In fact, the fibres of $Q_0\circ h_a$ are
obtained by pulling back those of $Q_0$ by $h_a$, which has five simple
sheets except over $0,a,\infty$. As $a$ runs through $A$, the
points $a$ all have the image $0$ and the local degree one under $F$,
hence the same image and the same local degree under $Q_0$, while $0$
and $\infty$ do not depend on $a$. Note also that both finite orders
are at least two, that is, both $0$ and $1$ are branch values, since a
polynomial with at most one finite branch value has cyclic monodromy,
whereas the monodromy group of $Q_0\circ h_a$ acts on a block through
the monodromy group $A_5$ of $h_a$.

We may therefore choose $e$ as in Section~\ref{tree}, so that the three
numbers \eqref{orders} are pairwise distinct, and since the passport
does not depend on $a$, neither does $e$. We put $Q=\eta_e\circ Q_0$,
we let $m=\deg Q$, and we let $T_a$ be the tree of the Belyi polynomial
$f_a=Q(a\,w)$, of degree $5m$. The trees $T_a$ have again a common
passport. Moreover the hypotheses of Proposition~\ref{marks} hold for
$Q$ and $h_a$, since $Q$ is a polynomial, $\Mon(h_a)=A_5$ is nonabelian
simple, and $h_a$ has type $(2,3,5)$, so that $r\neq s$. By
Lemma~\ref{recovery}, every $\Mon(f_a)$ is then conjugate in
$\mathfrak S_{5m}$ to $A_5\wr\Mon(Q)$ in its imprimitive action. The
regular coverings have the same degree, namely the order of
this group, and the same ordered type, given by the common passport,
and by Riemann--Hurwitz they have the same genus. We write
$\widetilde T_a=(X_a,\beta_a)$. By ``Passing to the surface'' in
Section~\ref{tree}, applied to $f=Q_0(a\,w)$, the normalizer of the
surface group of $X_a$ is the triangle group with periods
\eqref{orders}, and in particular $\beta_a$ is the quotient map by
$\Aut X_a$.
\subsection*{The tree and the quotient}
\begin{proposition}\label{colours}
Label the three cone points of $X_a/\Aut X_a$ by $0,1,\infty$ as
$\beta_a$ does. Then $T_a$ is both the unique dessin of least degree
and the unique tree of any degree having regular covering
$(X_a,\beta_a)$, and $\Aut T_a=1$. Of the other five labellings, only
the one interchanging $0$ and $1$ gives rise to a tree, namely the tree
$T_a^\vee$ obtained from $T_a$ by interchanging the two colours.
\end{proposition}

\begin{proof}
Proposition~\ref{minimum}, applied with $P=\Mon(Q)$, and the remark
after its proof give the assertions about least degree and
automorphisms, the least degree being $5m$. Now, a tree with this
regular covering has as many edges as the order of the monodromy
around its only face, since this monodromy acts on the edges as a
single cycle and the action is faithful. For the given labelling this
order is the order $5m$ of $\beta_a$ over $\infty$, so that a tree with
this labelling has $5m$ edges, the least possible degree, and the
assertion about arbitrary trees follows from the uniqueness in least
degree.

Suppose next that we change the labelling. Which of the three points
can then correspond to the face? Over $0$ the polynomial $\eta_e$ has
the simple point $e/(e-1)$, and over $1$ it has $e-2$ simple points
different from $1$. None of these points belongs to $\{0,1,\infty\}$.
Any inverse image by $Q_0$ of one of them is different from $0$, $a$
and $\infty$, since $Q_0$ takes these three points into
$\{0,1,\infty\}$. Hence in each of the fibres of $Q$ over $0$ and over
$1$ there is a point which is not a branch value of $h_a$, and
Lemma~\ref{face} shows that neither $0$ nor $1$ can correspond to the
face, whatever the degree of the proposed tree, since the monodromy
around the face of a tree acts faithfully on its edges as a cycle
through all of them. This leaves only the original face. Finally,
interchanging $0$ and $1$ replaces $f_a$ by $1-f_a$ and $\beta_a$ by
$1-\beta_a$, and the same argument as before gives uniqueness. The two
dessins $T_a$ and $T_a^\vee$ are not isomorphic, since their orders at
zero, $(e-1)l_0$ and $2l_1$, are different.
\end{proof}

It follows that $X_a$ by itself determines the plane tree without its
colouring. The orientation is supplied by the complex structure, and we
do not identify a tree with its mirror image, which corresponds to
complex conjugation. To recover the original colouring one must
specify which of the remaining periods corresponds to black vertices,
in our case $(e-1)l_0$. Choosing the smaller period would be another
possible convention. We stress that all these assertions concern the
quotient by the full group, with no restriction on what may happen for
a proper subgroup.
\subsection*{Distinguishing the curves}
\begin{proposition}\label{distinct}
For $a\in A$ and $\sigma\in\GQ$ we have $T_{\sigma(a)}\cong T_a^\sigma$,
and hence $\widetilde T_{\sigma(a)}\cong\widetilde T_a^\sigma$ and
$X_{\sigma(a)}\cong X_a^\sigma$. If $a\neq b$, then $X_a\not\cong X_b$,
and hence $\widetilde T_a\not\cong\widetilde T_b$ and
$T_a\not\cong T_b$. In particular the fields of moduli of $T_a$,
$\widetilde T_a$ and $X_a$ all equal $\Q(a)$.
\end{proposition}

\begin{proof}
Since $Q$ and $w$ have rational coefficients we have
$f_a^\sigma=f_{\sigma(a)}$, and therefore $T_a^\sigma\cong T_{\sigma(a)}$.
Forming the regular covering commutes with conjugation, as one sees by
taking the Galois closure of the extension of function fields over
$\overline{\Q}(t)$, and this gives the other two isomorphisms.

Now suppose that $X_a\cong X_b$. Such an isomorphism conjugates
$\Aut X_a$ onto $\Aut X_b$, and so it induces an isomorphism of the
quotients, possibly permuting the three cone points. Therefore $T_b$ is
a tree whose regular covering is $X_a\to X_a/\Aut X_a$ with some
labelling of the cone points, and by Proposition~\ref{colours} it is
isomorphic to $T_a$ or to $T_a^\vee$. The second possibility is
excluded, because $T_a$ and $T_b$ have the same passport, whose orders
at $0$ and at $1$ are different. Finally, an isomorphism
$T_a\cong T_b$ induces an isomorphism of the regular coverings over the
base, and Lemma~\ref{comparison}, whose hypotheses hold by the choice
of $A$, gives $a=b$.

It follows from the two preceding paragraphs that the stabilizer in
$\GQ$ of the isomorphism class of each of $T_a$, $\widetilde T_a$ and
$X_a$ is the stabilizer of $a$, namely $\Gal(\overline{\Q}/\Q(a))$.
\end{proof}
\subsection*{A point on the regular covering}
\begin{proposition}\label{point}
For any $t_0\in\Q\setminus\{0,1\}$ the pair $(X_a,\beta_a)$ has a model
over $\Q(a)$ with a $\Q(a)$-rational point above $t_0$.
\end{proposition}

\begin{proof}
Let us recall the descent argument for a Galois covering
\cite{CH,We}. We choose a point $\xi\in X_a$ above $t_0$. For every
$\sigma\in\GQ$ fixing $\Q(a)$ there is, by Proposition~\ref{distinct},
an isomorphism of the pair $(X_a,\beta_a)$ with its conjugate, and
since $t_0$ is rational, $\xi^\sigma$ lies above $t_0$ on the conjugate
pair. Now two such isomorphisms differ by a deck transformation, and
the deck group acts simply transitively on the fibre over $t_0$, which
is not a branch value. Hence there is exactly one such isomorphism
taking $\xi$ to $\xi^\sigma$. By uniqueness, composing two of these
isomorphisms, with the appropriate conjugation, gives the one
corresponding to the product, and this is Weil's cocycle condition for
the pointed pair. All the data can be taken over a finite Galois
extension of $\Q(a)$, since the pointed pair has only finitely many
conjugates and the isomorphisms are unique, and descent gives a model over $\Q(a)$ on which $\xi$
becomes a $\Q(a)$-rational point.
\end{proof}
\begin{proof}[Completion of the proof of Theorems A and B]
Reindexing the trees and their regular coverings by the original
set, we write $T_\alpha$ and $(X_\alpha,\beta_\alpha)$ for those
constructed with $a=c_0+\alpha$.
The auxiliary rational point of $A$, if any, is discarded, but we keep
$F$, and hence $Q$. The map $\alpha\mapsto c_0+\alpha$ is a Galois
equivariant injection of $\Omega$ into $A$, and
$\Q(c_0+\alpha)=\Q(\alpha)$, so that Proposition~\ref{distinct} gives
$T_{\sigma(\alpha)}\cong T_\alpha^\sigma$ for $\sigma\in\GQ$, shows that
the curves $X_\alpha$ are pairwise non-isomorphic, and identifies the
three fields of moduli with $\Q(\alpha)$. Proposition~\ref{colours}
shows that each $T_\alpha$ is recovered from $X_\alpha$ as in
Theorem~A, and that it has trivial automorphism group. As we have seen,
the trees have a common passport, their monodromy groups are conjugate
in $\mathfrak S_{5m}$ to $A_5\wr\Mon(Q)$, and their regular coverings
have the same ordered type and the same genus $g_e$. The Belyi
polynomial $f_{c_0+\alpha}$ has coefficients in $\Q(\alpha)$, since $Q$
and $w$ have rational coefficients, and Proposition~\ref{point} gives
the model of the regular covering with a rational point over $t_0$.

All this holds for every $e\geq5$ except at most three values, one for
each pair of the numbers \eqref{orders} that might coincide. Since
$m=e\deg Q_0$ and
$|\Aut X_\alpha|=|A_5\wr\Mon(Q)|=60^m|\Mon(Q)|\geq60^m$, Hurwitz's
bound $|\Aut X_\alpha|\leq84(g_e-1)$ shows that $g_e$ is unbounded as
$e$ grows, so that infinitely many genera occur. This proves
Theorem~B, and Theorem~A follows as explained after its statement.
\end{proof}
\begin{cor}
The absolute Galois group acts faithfully on the plane trees whose
regular coverings are maximal dessins, on these maximal dessins and on
their underlying curves.
\end{cor}
\begin{proof}
Given $\sigma\ne1$, take $a$ with $\sigma(a)\ne a$ and apply
Theorem~A to $\Q(a)$. The stabilizer of each of the three objects
is $\Gal(\overline{\Q}/\Q(a))$, which does not contain $\sigma$.
\end{proof}

In fact, on the families constructed here forgetting the colours
gives an equivariant bijection between the underlying curves and
the uncoloured plane trees, since interchanging colours commutes
with Galois conjugation, and either colouring gives the same
underlying curve on taking the regular covering.

For faithfulness on dessins of a given genus see \cite{BL}.
Gonz\'alez-Diez and Jaikin-Zapirain prove faithfulness on regular
dessins and on quasiplatonic curves even for a fixed hyperbolic
type \cite[Theorems~29 and~31, long version]{GJ}. Here we restrict
the origin of the maximal dessin and necessarily allow the type
to vary.

\section{Two trees with twenty edges}\label{example}

Let $a_\pm=1\pm\sqrt2$ and take
\[
 F(t)=t^2-2t-1,\qquad Q(t)=1-(F(t)+1)^2=1-t^2(t-2)^2.
\]
This $Q$ is the polynomial $Q_0$ given by the construction of
Section~\ref{construction} for $A=\{a_+,a_-\}$. See the proof of
Proposition~\ref{quadratic}. The set $Q^{-1}([0,1])$ is the real
interval with successive vertices
\[
              a_-,\quad 0,\quad 1,\quad 2,\quad a_+ ,
\]
alternately black and white, starting with black. Each of its four
subintervals maps bijectively onto $[0,1]$, accounting for the whole
degree. The passport of $Q(a_\pm w)$ is
\[
                  (3\,2^5\,1^7,\quad 4^2\,2^6,\quad 20).
\]
Thus the orders are $6,4,20$. These orders are pairwise distinct and at
least four, as required in Section~\ref{tree}, and the fibres of $Q$
over $0$ and $1$ contain the points $1$ and $2$, which are not marks,
as required in the proof of Proposition~\ref{colours}. Since securing
these two properties was the only role of $\eta_e$ in
Section~\ref{construction}, the conclusions of that section hold for
$Q(a_\pm w)$ without composing with $\eta_e$.

\begin{figure}[htbp]
\centering
\begin{tikzpicture}[x=.84cm,y=.84cm,line width=.72pt,
 blackdot/.style={circle,draw,fill=black,inner sep=0pt,minimum size=5.1pt},
 whitedot/.style={circle,draw,fill=white,inner sep=0pt,minimum size=5.9pt},
 lab/.style={font=\scriptsize,inner sep=1.6pt}]
\foreach \offset/\k/\a/\b/\sg in {0/3/1.97/1.86/+,9/1/1.54/1.24/-}{
 \begin{scope}[shift={(\offset,0)}]
 \coordinate (O) at (0,0);
 \foreach \i in {1,...,4}{
  \pgfmathtruncatemacro{\j}{\i-1}
  \draw (0,-.84*\j)--node[lab,right]{\i}(0,-.84*\i);
 }
 \foreach \i in {1,3} \node[whitedot] at (0,-.84*\i){};
 \foreach \i in {2,4} \node[blackdot] at (0,-.84*\i){};
 \foreach \side/\base/\anch/\other in {1/4/west/east,-1/12/east/west}{
   \begin{scope}[xscale=\side]
   \foreach \i in {1,...,\k}{
     \pgfmathtruncatemacro{\n}{\base+\i}
     \draw ({\a*(\i-1)/\k},{\b*(\i-1)/\k})--
       node[lab,above=1.6pt,xshift={-3pt*\side}]{\n}({\a*\i/\k},{\b*\i/\k});
     \pgfmathtruncatemacro{\n}{\base+4+\i}
     \draw ({\a+.68*(\i-1)},\b)--node[lab,above=1pt]{\n}({\a+.68*\i},\b);
   }
   \pgfmathtruncatemacro{\j}{4-\k}
   \foreach \i in {1,...,\j}{
    \foreach \sign/\inc/\pos in {-1/0/\anch,1/4/\other}{
     \pgfmathtruncatemacro{\n}{\base+\k+\inc+\i}
     \draw (\a,{\b+\sign*.90*(\i-1)})--
       node[lab,anchor=\pos]{\n}(\a,{\b+\sign*.90*\i});
    }
   }
   \ifnum\k=3
    \node[whitedot] at ({\a/3},{\b/3}){};
    \node[blackdot] at ({2*\a/3},{2*\b/3}){};
    \node[whitedot] at ({\a+1.36},\b){};
    \node[blackdot] at ({\a+2.04},\b){};
   \else
    \foreach \sign in {-1,1}{
      \node[whitedot] at (\a,{\b+\sign*1.80}){};
      \node[blackdot] at (\a,{\b+\sign*2.70}){};
    }
   \fi
   \node[blackdot] at ({\a+.68},\b){};
   \node[blackdot] at (\a,{\b+.90}){};
   \node[blackdot] at (\a,{\b-.90}){};
   \node[whitedot] at (\a,\b){};
   \end{scope}
 }
 \node[blackdot] at (O){};
 \node at (0,-4.02){$a_{\sg}=1\sg\sqrt2$};
 \end{scope}
}
\end{tikzpicture}
\caption{The trees of $Q(a_+w)$ and $Q(a_-w)$, with edges numbered as
in the monodromy generators of Section~\ref{example}. The vertical path consists of the real
points of each tree, from the trivalent vertex $z=1$ to a leaf. Since
$Q$, $w$ and $a_\pm$ are real, complex conjugation preserves each tree,
acting as the reflection in this path.}\label{fig}
\end{figure}
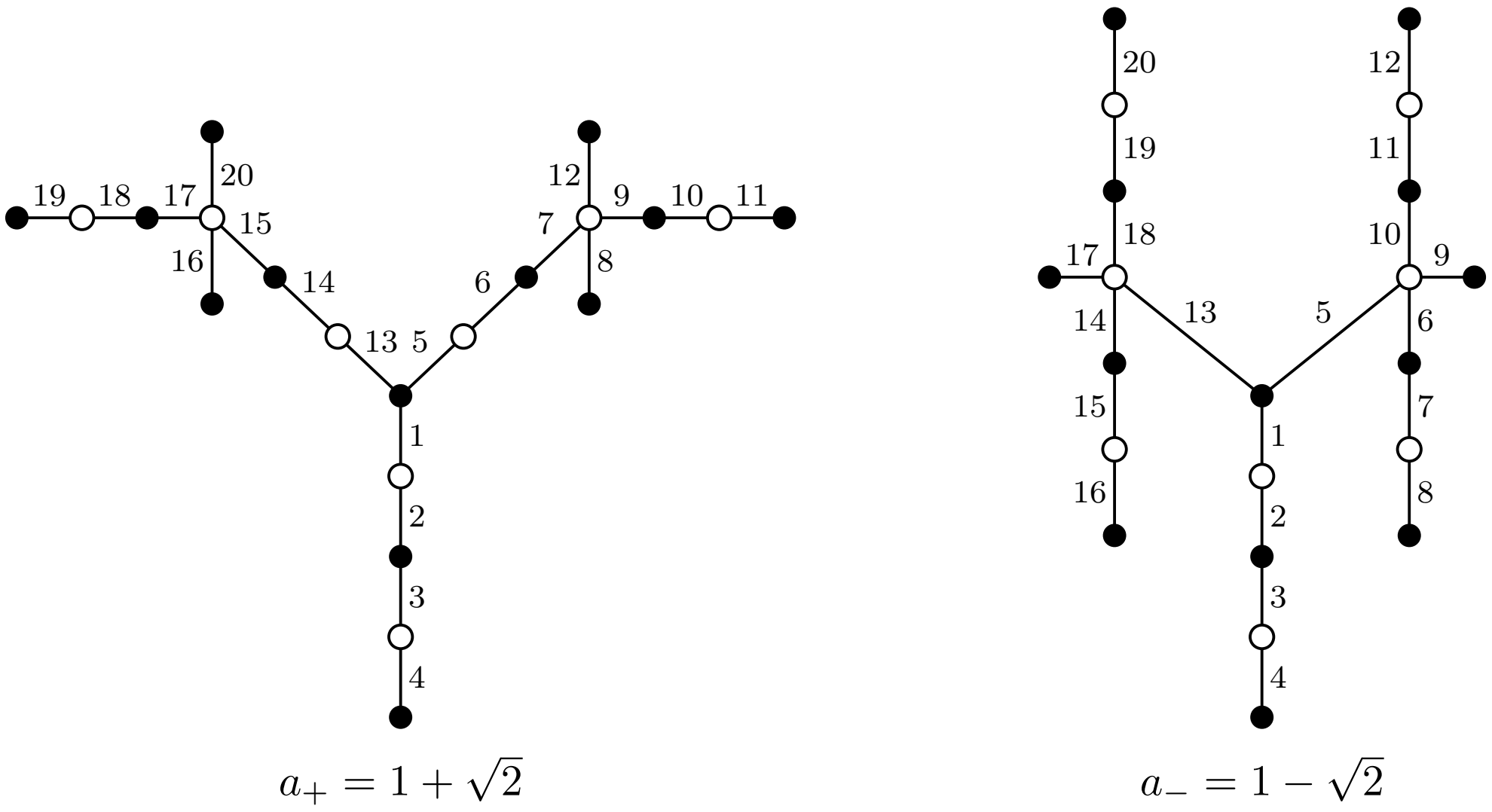

Let us draw the trees $T_\pm$ of $f_\pm=Q(a_\pm w)$, that is, the
inverse images under $h_{a_\pm}=a_\pm w$ of $Q^{-1}([0,1])=[a_-,a_+]$,
whose vertices $a_-,1,a_+$ are black and $0,2$ white. First take the
inverse image of the segment between $0$ and $a_\pm$, ignoring the
vertices $1$ and $2$. It is $w^{-1}([0,1])$ with the colours
interchanged. We have a black vertex of valency three over $a_\pm$, joined to
three white vertices over $0$, two of which are also joined to a black
leaf. This is in fact the only plane tree with valencies $3,1,1$ and
$2,2,1$. Now restore the vertices $1$ and $2$. Since $h_{a_\pm}$ is
unramified over the open segment, each of the five edges becomes a path
of length three for $a_+$ and of length one for $a_-$. Next add the
inverse image of the rest of the interval, of length one for $a_+$ and
three for $a_-$. At a white vertex over $0$ where $h_{a_\pm}$ has local degree
$j$ there are $j$ paths of each kind, alternating around it, and each
new path ends in a black leaf, since $h_{a_\pm}$ is unramified over the
far end of the interval. This gives Figure~\ref{fig}, with
$5\cdot4=20$ edges and the passport above. The two white vertices of
valency four are at distance three from the trivalent vertex for $a_+$
and at distance one for $a_-$, which distinguishes the two trees.

Reading the edges anticlockwise at the black and white vertices,
respectively, we obtain the following generators $x_0^\pm,x_1^\pm$ of
the monodromy groups, where $\pm$ refers to the tree of $a_\pm$. We
compose permutations from right to left, so the third generator is
$x_\infty^\pm=(x_0^\pm x_1^\pm)^{-1}$.
\begin{align*}
 x_0^+&=(1\,5\,13)(2\,3)(6\,7)(9\,10)(14\,15)(17\,18),\\
 x_1^+&=(1\,2)(3\,4)(5\,6)(7\,8\,9\,12)(10\,11)
       (13\,14)(15\,20\,17\,16)(18\,19),\\[2pt]
 x_0^-&=(1\,5\,13)(2\,3)(6\,7)(10\,11)(14\,15)(18\,19),\\
 x_1^-&=(1\,2)(3\,4)(5\,6\,9\,10)(7\,8)(11\,12)
       (13\,18\,17\,14)(15\,16)(19\,20).
\end{align*}

The monodromy group of $Q$ has order eight. In fact, it lies in
$C_2\wr C_2$, which has order eight, since $Q=(1-(s+1)^2)\circ F$ is a
composite of two quadratic polynomials. It contains a four-cycle,
the monodromy at infinity, and a transposition, the monodromy around
$0$, since $Q=-F\,(t-1)^2$ has one double and two simple zeros. Since no power
of the four-cycle is a transposition, the order is a multiple of
four greater than four. By
Lemma~\ref{recovery} the monodromy group of either tree has order
$60^4\cdot8$, and by Riemann--Hurwitz the genus of either regular
covering is
\[
            1+\frac{8\cdot60^4}{2}
            \left(1-\frac16-\frac14-\frac1{20}\right)=27\,648\,001.
\]
Notice that the least genus of a quasiplatonic curve with
field of moduli $\Q(\sqrt2)$ is eight, by the classification of
Conder, Jones, Streit and Wolfart \cite[\S4]{CJSW}. See
Section~\ref{genus}.

\section{The quasiplatonic genus of a number field}\label{genus}

Let $K\subset\overline{\Q}$ be a number field. By Theorem~A, $K$ is the
field of moduli of some quasiplatonic curve, so we may define the
quasiplatonic genus of $K$ as
\[
 \qp(K)=\min\{g_X: X\text{ quasiplatonic},\ g_X\geq2,\ M(X)=K\}.
\]
For instance, $\qp(\Q(\sqrt2))=8$. This follows from the
computer-assisted classification of quasiplatonic curves of low genus
by Conder, Jones, Streit and Wolfart \cite[\S4, pp.~171--173]{CJSW},
using the field of moduli of the curve rather than that of the regular
dessin. Up to genus six only $\Q$ occurs. In genus seven the only
further field is $\Q(\sqrt{-3})$, so $\qp(\Q(\sqrt{-3}))=7$. In
genus eight two curves of type $(2,3,8)$ have field of moduli
$\Q(\sqrt2)$.

Let $d(K)$ be the least degree of a dessin with field of moduli $K$.
Zapponi \cite[Theorems~4 and~7]{Z} shows that $d(K)$ is at least the
largest prime ramified in $K$, and that, for number fields of a given
degree $n=[K:\Q]$, $d(K)$ is bounded above by a polynomial in $|D_K|$
depending only on $n$. Here $D_K$ denotes the discriminant of $K$. For the quasiplatonic genus we obtain similar lower bounds,
including one in terms of $n$. In the upper bound it is now the
\emph{logarithm} of the genus which is bounded by a polynomial.

\begin{thc}
Let $K$ be a number field of degree $n=[K:\Q]$ and discriminant $D_K$,
and let $g=\qp(K)$. Then
\[
 n\leq14(g-1),\qquad \rad(D_K)\leq84(g-1),\qquad
 g\geq p-1\quad\text{for every prime }p\mid D_K ,
\]
where $\rad(D_K)$ is the product of the distinct primes dividing
$D_K$. For $n\geq2$ we have
\[
               \log g\ll_n|D_K|^{n!\,n(n-1)/4}\log(2|D_K|).
\]
\end{thc}

The proof of Theorem~C occupies the rest of this section. The first
inequality follows from Proposition~\ref{fourteen}, and the second and
third ones from Proposition~\ref{ramified}, applied to a quasiplatonic
curve $X$ of genus $\qp(K)$ with $M(X)=K$. The last bound follows from
Proposition~\ref{upper}, since $\qp(K)\leq g_X$ for the curve $X$
constructed there. These propositions are proved in
Subsections~\ref{ss:count}, \ref{ss:ramified} and~\ref{ss:upper},
respectively. Before the general case, we treat in
Subsection~\ref{ss:quadratic} the case of quadratic fields, where the
tree of Theorem~A can be retained and the argument is simplest.
\subsection{Counting conjugates}\label{ss:count}
\begin{proposition}\label{fourteen}
For every regular dessin $(X,\beta)$ of genus $g\geq2$ we have
\[
 [M(X):\Q]\leq [M(X,\beta):\Q]\leq14(g-1).
\]
In particular $[K:\Q]\leq14(g-1)$ whenever $X$ has field of moduli $K$.
\end{proposition}

\begin{proof}
Let $G=\Aut(X,\beta)$ be the group of deck transformations of $\beta$,
so that $G\simeq\Delta/\Gamma$ and $\beta$ is the quotient map
$X\to X/G$. Notice that $G$ may be a proper subgroup of $\Aut X$. Choose two of the
images in $G$ of the canonical elliptic generators
$\delta_0,\delta_1,\delta_\infty$ of $\Delta$, say $x,y$, of orders
$r,s$, and put $M_0=\lcm(r,s)$. The degree $[M(X,\beta):\Q]$ is the
number of non-isomorphic conjugates of $(X,\beta)$. We claim that
\begin{equation}\label{bound}
 [M(X,\beta):\Q]\leq
 \frac{\varphi(M_0)\,|G|\,|Z(G)|}{|C_G(x)|\,|C_G(y)|}
 \leq |G|\frac{\varphi(M_0)}{M_0},
\end{equation}
where $\varphi$ is Euler's function, $C_G(x)$ denotes the centralizer
of $x$ in $G$ and $Z(G)$ the centre of $G$.

Indeed, identify $G$ with the group of the conjugate dessin by
sending each automorphism to its conjugate. A positive rotation
at a point of index $r$ has multiplier $\exp(2\pi i/r)$. If
$\sigma$ takes the $M_0$-th roots of unity to their $j$-th powers,
the conjugate rotation has multiplier $\exp(2\pi i j/r)$. Thus to
obtain the positive rotation again we must raise it to the power
$k$, where $jk\equiv1\bmod M_0$. The same $k$ works at the second
point. This is the multiplier argument of Streit and Wolfart
\cite[Lemma~4]{SW} (see also Jones, Streit and Wolfart
\cite[equation~(2)]{JSW}). Changing the points above either branch
value only conjugates the corresponding generator. Hence the two
generators of the conjugate dessin lie in the classes of $x^k$ and
$y^k$, respectively. They need not be simultaneously conjugate to this
pair.

For each of the $\varphi(M_0)$ possible $k$ there are at most
$|G|^2/(|C_G(x)|\,|C_G(y)|)$ pairs in these classes, since taking
powers coprime to the orders preserves centralizers. We need only
count generating pairs. Each orbit of generating pairs under
simultaneous conjugation has $|G|/|Z(G)|$ elements, since the
stabilizer of a generating pair is $C_G(x)\cap C_G(y)=Z(G)$, and it
determines a single dessin. This proves the first inequality. For the
second, notice that
\[
     \frac{|C_G(x)|\,|C_G(y)|}{|Z(G)|}=|C_G(x)C_G(y)|,
\]
since $C_G(x)\cap C_G(y)=Z(G)$. Although the product on the right need
not be a subgroup, it is a union of right cosets of $C_G(x)$ and of
left cosets of $C_G(y)$. In particular its cardinality is a multiple
of $\lcm(|C_G(x)|,|C_G(y)|)$, and hence of $M_0$, since $x\in C_G(x)$
and $y\in C_G(y)$.

We are now ready to prove the bound $14(g-1)$. We may use any two
periods in \eqref{bound}, completing them to a canonical triple by
cyclic permutation, and we write $r\le s\le t$ for the periods in
increasing order. Recall that, by Riemann--Hurwitz,
\[
          \frac{|G|}{g-1}=\frac{2}{1-1/r-1/s-1/t}.
\]
We distinguish several cases.

\emph{Case 1. $r\ge3$.} The right hand side is then at most 12, except
for the types $(3,3,4)$ and $(3,3,5)$, and \eqref{bound} gives degree at
most $12(g-1)$, since $\varphi(M_0)\leq M_0$. In the two exceptional
cases we take the periods $3,4$ and $3,5$, respectively. Then
$\varphi(M_0)/M_0$ equals $4/12$ and $8/15$, and the degree divided by
$g-1$ is at most $24/3=8$ and $15\cdot8/15=8$, respectively.

\emph{Case 2. $r=2$ and the type is not $(2,3,7)$, $(2,3,8)$ or
$(2,4,5)$.} Taking the two smallest periods we save at least a factor
two, since $M_0$ is even, and a factor three when $s=3$, since then
$M_0=6$. This suffices for $s\ge5$, for $s=4$ and $t\ge6$, and for
$s=3$ and $t\ge9$, and it gives at most $10$, $12$ and $12$ times
$g-1$, respectively.

\emph{Case 3. The types $(2,3,7)$, $(2,3,8)$ and $(2,4,5)$.} By
Riemann--Hurwitz, $|G|$ is respectively $84$, $48$ or $40$ times
$g-1$. In particular $4$ divides $|G|$.

Let now $x$ be the involution and let $\Sigma_2$ be a Sylow 2-subgroup
of $G$ containing it. We claim that $4$ divides $|C_G(x)|$. In fact, if
$x$ is central in $\Sigma_2$ this is clear, and otherwise $x$ together
with a central involution of $\Sigma_2$ generates a group of order four
in its centralizer. We choose the other generator $y$ of order $q$,
where $q=3$ in the first two cases and $q=5$ in the last one. Then $4q$
divides $|C_G(x)C_G(y)|$, by the argument above, whereas $M_0=2q$ and
$\varphi(2q)=q-1$. By the first inequality in \eqref{bound} the degree
is at most $(q-1)|G|/(4q)$, and therefore the three bounds are
\[
          84\cdot\frac{2}{12}=14,\qquad
          48\cdot\frac{2}{12}=8,\qquad
          40\cdot\frac{4}{20}=8
\]
times $g-1$. This proves the bound for the regular dessin, and the
bound for the curve follows, since forgetting the function can only
decrease the field of moduli.
\end{proof}
\subsection{Ramified primes}\label{ss:ramified}
\begin{proposition}\label{ramified}
Let $X$ be a quasiplatonic curve of genus $g\geq2$ with field of moduli
$K$, and let $D_K$ be the discriminant of $K$. Then
$\rad(D_K)\leq84(g-1)$, and $g\geq p-1$ for every prime $p$ dividing
$D_K$.
\end{proposition}

\begin{proof}
Choose a regular dessin $(X,\beta)$, with group
$G=\Aut(X,\beta)$. Its field of moduli $M(X,\beta)$ contains $M(X)=K$,
since forgetting $\beta$ can only decrease the field of moduli, and
specifying moreover the action of $G$, that is, regarding $(X,\beta)$ as
a $G$-covering of $\PP^1$ branched at $0,1,\infty$, can only enlarge it
further. By Beckmann's Corollary~5.7 \cite{Be}, the field of moduli of
this $G$-covering is unramified outside the primes dividing $|G|$, and
so is its subfield $K$. It follows that every prime dividing
$D_K$ divides $|G|$, so that $\rad(D_K)$ divides $|G|$, and the first
assertion follows from Hurwitz's bound $|G|\leq84(g-1)$.

Now let $p$ be a prime dividing $D_K$. We have just seen that $p$
divides $|G|$, and by Cauchy's theorem $G$ contains then an
automorphism $\tau$ of order $p$. If $\tau$ has $c$ fixed points and
$X/\langle\tau\rangle$ has genus $g_0$, Riemann--Hurwitz gives
\[
                       2g-2=p(2g_0-2)+c(p-1),
\]
and we distinguish three cases according to the value of $g_0$. If
$g_0\geq2$, then clearly $g\geq p+1$. If $g_0=1$, then $c\geq2$, since
$c=0$ would give $g=1$, and $c=1$ is impossible because the monodromy
around the single branch point would be a commutator in the cyclic
group $\langle\tau\rangle$, hence trivial. Thus $g\geq p$. Finally,
if $g_0=0$ we have $c\geq3$, since $c\leq2$ would give $g\leq0$.
Equality would give a cyclic covering of $\PP^1$ branched over three
points, hence a curve defined over $\Q$ \cite[Proposition~3]{CJSW}. In
fact one can normalize the branch points to $0,1,\infty$ and the curve
to $y^p=x^i(x-1)^j$ with the prescribed local monodromies. But this is
impossible, since $p$ ramifies in $M(X)=K$, whereas a curve defined
over $\Q$ has field of moduli $\Q$. Thus $c\geq4$, so that
$2g-2\geq-2p+4(p-1)$, and $g\geq p-1$.
\end{proof}
\subsection{Quadratic fields}\label{ss:quadratic}
For quadratic fields we can retain the tree and all the conclusions of
Theorem~A, and the construction of Section~\ref{construction} can be
made completely explicit. The reader may compare the following
proposition with the linear bound for the Belyi degree in
\cite[Proposition~14]{Z}.
\begin{proposition}\label{quadratic}
Let $K=\Q(\sqrt D)$, with $D\neq0,1$ a squarefree integer. Then the
tree of Theorem~A can be taken with at most $80(|D|+1)$ edges, and the
genus $g_X$ of its regular covering satisfies
$\log g_X\ll|D_K|\log(2|D_K|)$.
\end{proposition}

\begin{proof}
We apply the construction of Section~\ref{construction} to
$\Omega=A=\{a_+,a_-\}$, where $a_\pm=1\pm\sqrt D$. Both numbers
are nonzero and their sum is two, so no translation is needed.
Now $F(t)=(t-1)^2-D$. To $0$, $F(0)=1-D$ and the critical value
$-D$ of $F$ we first add $D$, obtaining $D,1,0$. If $D>1$ we divide
by $D$, so the interior point becomes $1/D$. If $D<0$ the affine
map $x\mapsto(x-D)/(1-D)$ sends the extremes to $0$ and $1$ and
the interior point to $|D|/(1-D)$. Thus in the notation of
\eqref{psi} we can take
\[
 R(t)=\psi_{1,D-1}\Bigl(\frac{t+D}{D}\Bigr)\ \text{ if }D>1,\qquad
 R(t)=\psi_{|D|,1}\Bigl(\frac{t}{1-D}\Bigr)\ \text{ if }D<0 .
\]
Then $R$ sends $0$, $F(0)$ and $-D$ into $\{0,1\}$, and its finite
critical values lie in $\{0,1\}$. Therefore $Q_0=R\circ F$ is a
polynomial as in Section~\ref{construction}, obtained from $(t-1)^2$ by
composing with an affine map and with $\psi_{k,\ell}$, and its degree
is $2(k+\ell)\leq2(|D|+1)$. For $D=2$ this $Q_0$ is precisely the
polynomial of Section~\ref{example}. Propositions~\ref{colours},
\ref{distinct} and~\ref{point} apply then to $Q=\eta_e\circ Q_0$, and
since $e\geq5$ and at most three values of $e$ fail, we may take
$e\leq8$. The tree has therefore
$5\deg Q\leq5\cdot8\cdot2(|D|+1)=80(|D|+1)$ edges.

As for the genus, let $d$ be the number of edges and $G$ the
monodromy group, which is the automorphism group of the regular
covering. Since $G$ acts faithfully on the $d$ edges, we have
$|G|\leq d!$, and Riemann--Hurwitz gives
$2g_X-2<|G|$, so that
$\log g_X\leq\log d!\leq d\log d$. Finally $|D|\leq|D_K|$ and
$|D_K|\geq3$, so that $d\leq160|D_K|$, which gives the bound.
\end{proof}
\subsection{An upper bound in arbitrary degree}\label{ss:upper}
In this subsection we prove the upper bound in Theorem~C. For a field
of arbitrary degree we give up the condition that the dessin be a tree,
and we follow instead the construction in the proof of
\cite[Theorem~7]{Z}, keeping track of the two marks and of the fibre
through infinity, which are what we need in order to apply the results
of Sections~\ref{composition} and~\ref{construction}.
\begin{proposition}\label{upper}
Let $K$ be a number field of degree $n\geq2$. Then $K$ is the field of
moduli of a quasiplatonic curve $X$ with
\[
  \log g_X\ll_n|D_K|^{n!\,n(n-1)/4}\log(2|D_K|).
\]
\end{proposition}

The first ingredient is an integral generator of $K$ of controlled
size, whose existence follows from a standard argument in the geometry
of numbers.
\begin{lemma}\label{small}
There is an algebraic integer $a$ with $K=\Q(a)$ and
$\Tr_{K/\Q}(a)\neq0$ such that $|\sigma(a)|\leq C_n|D_K|^{1/2}$ for
every embedding $\sigma:K\to\C$, where $C_n$ depends only on $n$.
\end{lemma}

\begin{proof}
Let $r_1$ and $r_2$ be the numbers of real embeddings and of pairs of
complex embeddings of $K$, and let
$\iota:K\to\mathbb R^{r_1}\times\C^{r_2}=\mathbb R^n$ be the Minkowski
embedding, with the Euclidean norm. It is well known that $\iota$ maps
the ring of integers $\mathcal O_K$ onto a lattice $\mathcal L$ of
covolume $2^{-r_2}|D_K|^{1/2}$, and clearly
$|\sigma(\alpha)|\leq|\iota(\alpha)|$ for every $\alpha\in K$ and every
$\sigma$. Note that distinct points of $\mathcal L$ are at distance at
least one. In fact, if $\alpha\in\mathcal O_K$ is nonzero, then
$\prod_\sigma|\sigma(\alpha)|=|N_{K/\Q}(\alpha)|\geq1$, so that some
$|\sigma(\alpha)|$ is at least one, and
$|\iota(\alpha)|\geq1$.

We first find many lattice points in a ball of controlled radius. Let
$\mathcal F$ be a fundamental domain of $\mathcal L$ and let
$\varrho\geq1$. Since
$\int_{\mathcal F}\#(\mathcal L\cap B(x,\varrho))\,dx
=\operatorname{vol}B(\varrho)$, some ball $B(x,\varrho)$ contains at
least $\operatorname{vol}B(\varrho)/\operatorname{covol}(\mathcal L)
\gg_n\varrho^n|D_K|^{-1/2}$ points of $\mathcal L$, and translating by
one of them we obtain as many points of $\mathcal L$ in
$B(0,2\varrho)$.

Now we must discard the bad points. An element $a\in\mathcal O_K$
generates $K$ if and only if its $n$ conjugates $\sigma(a)$ are
distinct, so we must avoid the conditions $\Tr(a)=0$ and
$\sigma(a)=\tau(a)$ for $\sigma\neq\tau$. Each of them defines a proper
real subspace of $\mathbb R^n$ (for a complex equality, take its real
or imaginary part), and hence lies in one of at most $1+n(n-1)/2$
hyperplanes. If $P$ is one of these hyperplanes, the balls of radius
$1/2$ in $P$ centred at the points of $\mathcal L\cap P\cap
B(0,2\varrho)$ are disjoint, by the remark above, and they lie in
$P\cap B(0,2\varrho+1/2)$. Comparing volumes in $P$, we see that there
are at most $(4\varrho+1)^{n-1}\leq(5\varrho)^{n-1}$ such points.

Finally we take $\varrho=C|D_K|^{1/2}$. We have then
$\gg_nC^n|D_K|^{(n-1)/2}$ points, and we exclude at most
$(1+n(n-1)/2)(5C)^{n-1}|D_K|^{(n-1)/2}$ of them. For $C$ large in terms
of $n$ some point remains, and it satisfies the lemma with $C_n=2C$.
\end{proof}
\begin{proof}[Proof of Proposition~\ref{upper}]
The idea is to replace the polynomial $R$ of Section~\ref{construction}
by a rational function of controlled degree, and we proceed in three
steps. Let $a$ be as in Lemma~\ref{small}, let $F$ be its minimal
polynomial, and put $H_0=\max(1,\max_\sigma|\sigma(a)|)$, so that
$H_0\ll_n|D_K|^{1/2}$. Note that $a\neq0$, since $\Tr(a)\neq0$, so that
the $n+1$ numbers $0,\sigma(a)$ are distinct.

\emph{Step 1. A polynomial $U$ over $\Q$ taking all relevant values to
integers.} We construct a polynomial $U\in\Q[t]$, a finite set
$\mathcal E\subset\overline{\Q}$ and a number $H\geq1$ with the
following properties.
\begin{itemize}
\item[(i)] $\mathcal E$ is Galois invariant, has at most $n+1$
elements, and consists of algebraic integers of absolute value at most
$H$.
\item[(ii)] $\mathcal E$ contains $U(0)$, every $U(\sigma(a))$, and
every finite critical value of $U$.
\end{itemize}
We start with $U(t)=t$, $\mathcal E=\{0\}\cup\{\sigma(a)\}$ and
$H=H_0$, and we modify them as in Belyi's construction, taking care of
integrality. Let $\nu$ be the number of irrational elements of
$\mathcal E$. If $\nu=0$ we stop. Otherwise $\nu\geq2$, since an
irrational algebraic number has a conjugate distinct from it, and we
let $F_\nu$ be the monic polynomial whose roots are the irrational
elements of $\mathcal E$. Its coefficients are rational, since
$\mathcal E$ is Galois invariant, and they are algebraic integers, so
that $F_\nu\in\Z[t]$. We replace $U$ by $(\nu^\nu F_\nu)\circ U$, and
$\mathcal E$ by its image under $\nu^\nu F_\nu$ together with the
finite critical values of $\nu^\nu F_\nu$. The factor $\nu^\nu$, which
does not change the critical points, will ensure integrality.

Property (ii) follows at once from the chain rule, and the set
remains Galois invariant since $\nu^\nu F_\nu$ has rational
coefficients. As for the number of
elements, the polynomial $\nu^\nu F_\nu$ sends the $\nu$ irrational
elements to $0$ and the rational ones to rational numbers, and it has
at most $\nu-1$ finite critical values. The new set has therefore at
most $|\mathcal E|-\nu+1+(\nu-1)=|\mathcal E|$ elements, and at most
$\nu-1$ of them are irrational.

The new elements are again algebraic integers. In fact, rational
algebraic integers are integers, and $\nu^\nu F_\nu(\Z)\subset\Z$. On
the other hand, if $z$ is a critical point of $F_\nu$, then $\nu z$ is
a root of $\nu^{\nu-2}F_\nu'(t/\nu)$, which is a monic polynomial in
$\Z[t]$, so that $\nu z$ is an algebraic integer. Then
$\nu^\nu F_\nu(z)=\widehat F_\nu(\nu z)$, where
$\widehat F_\nu(t)=\nu^\nu F_\nu(t/\nu)$ is also monic in $\Z[t]$.

It remains to bound the new elements. By the Gauss--Lucas theorem the
critical points of $F_\nu$ lie in the convex hull of its roots, so they
have absolute value at most $H$, like the elements of $\mathcal E$. For
$|z|\leq H$ every factor $z-\xi$ in $F_\nu(z)=\prod_\xi(z-\xi)$,
where $\xi$ runs through the roots, has absolute value at most $2H$,
and hence $|\nu^\nu F_\nu(z)|\leq(2\nu H)^\nu$. We may therefore
replace $H$ by $(2\nu H)^\nu$.

Since $\nu$ decreases strictly, starting from $\nu=n$, the process
stops after at most $n-1$ steps. The degree of $U$ is the product of
the values of $\nu$ used, hence at most $n!$, and the final bound is
$H\ll_nH_0^{n!}\ll_n|D_K|^{n!/2}$. Note also that the first factor
applied is $n^nF$, so that $U=U_1\circ F$ for some polynomial
$U_1\in\Q[t]$. At the end $\mathcal E$ consists of integers, and we
adjoin to it, if necessary, some of the integers $0,\pm1$, so that
$\mathcal E=\{\kappa_1,\dots,\kappa_{n_1}\}$ with $3\leq n_1\leq n+1$
and $|\kappa_i|\leq H$.

\emph{Step 2. A rational function $\Psi$ taking the $\kappa_i$ to $0$
and $\infty$.} We use Granville's construction as presented by
Li\c{t}canu \cite[Lemma~4.1 and its proof]{L} (see also
\cite[proof of Theorem~7]{Z}), keeping track of the local degree at infinity.
Put
\[
 V(t)=\prod_i(t-\kappa_i),\quad \omega=\prod_{i<j}(\kappa_i-\kappa_j),
 \quad \varepsilon_i=\frac{\omega}{V'(\kappa_i)},\quad
 \Psi(t)=\prod_i(t-\kappa_i)^{\varepsilon_i}.
\]
Since $V'(\kappa_i)=\prod_{j\neq i}(\kappa_i-\kappa_j)$, each
$\varepsilon_i$ is, up to sign, the product of the
$(n_1-1)(n_1-2)/2$ differences $\kappa_j-\kappa_{j'}$, $j<j'$, not
involving $\kappa_i$. It is therefore a nonzero integer, and
$|\varepsilon_i|\leq(2H)^{n(n-1)/2}$, since $n_1\leq n+1$.

We now show that $\Psi$ is a Belyi function with the required
properties. By partial fractions,
$1/V(t)=\sum_i1/(V'(\kappa_i)(t-\kappa_i))$, so that
\[
   \frac{\Psi'}{\Psi}=\sum_i\frac{\varepsilon_i}{t-\kappa_i}
   =\frac{\omega}{V}.
\]
At infinity the middle term is $(\sum_i\varepsilon_i)/t+O(t^{-2})$,
whereas the right side is $O(t^{-n_1})$. Since $n_1\geq2$, it follows
that the exponents sum to zero, so that
$\Psi(t)=\prod_i(1-\kappa_i/t)^{\varepsilon_i}$ and $\Psi(\infty)=1$.
Moreover the identity $\Psi'/\Psi=\omega t^{-n_1}(1+O(1/t))$ shows that
$\Psi-1$ vanishes to order $n_1-1$ at infinity, that is, the local
degree of $\Psi$ there is $n_1-1\geq2$. Away from the $\kappa_i$ and
$\infty$, $\Psi$ takes values in $\C^\times$ and $\Psi'=\Psi\omega/V$
does not vanish, so that $\Psi$ is unramified there. We conclude that
$\Psi\in\Q(t)$ has branch values in $\{0,1,\infty\}$. It sends
$\kappa_i$ to $0$ or $\infty$ according to the sign of $\varepsilon_i$,
and its only ramified point over $1$ is $\infty$. Its degree is the sum
of the positive exponents, so
\[
                   \deg\Psi\leq n_1(2H)^{n(n-1)/2}
                   \ll_n|D_K|^{n!\,n(n-1)/4}.
\]

\emph{Step 3. The curve.} We now put $Q_0=\Psi\circ U\in\Q(t)$. Its
branch values are the images under $\Psi$ of the branch values of $U$,
which are $\infty$ and elements of $\mathcal E$, together with the
branch values of $\Psi$. Since $\Psi(\infty)=1$ and
$\Psi(\mathcal E)\subset\{0,\infty\}$, the branch values of $Q_0$ lie
in $\{0,1,\infty\}$. As for the marks, we have
$Q_0(0),Q_0(a)\in\Psi(\mathcal E)\subset\{0,\infty\}$. We also need
the fibre over $1$. There $U$ has local degree $\deg U$ at $\infty$,
and it is unramified over the other points of $\Psi^{-1}(1)$, which are
not in $\mathcal E$ and so are not critical values of $U$. Therefore
$Q_0$ has local degree $(n_1-1)\deg U$ at infinity and local degree one
at every other point over $1$.

It follows that $f_0=Q_0(a\,w)$ is a Belyi function, since $h_a=a\,w$
has branch values $0,a,\infty$, which $Q_0$ sends into $\{0,1,\infty\}$,
and that its order above $1$ is at least $5(n_1-1)\deg U\geq10$. We
choose $e\in\{5,6,7,8\}$ as in \eqref{orders} for $f_0$, and we put
$Q=\eta_e\circ Q_0=\eta_e\circ\Psi\circ U$ and $f_a=Q(a\,w)$. Since
$\eta_e(1)=1$ with local degree two, and the other points of
$\eta_e^{-1}(1)$ are simple and different from $0,1,\infty$, the fibre
of $Q$ through infinity consists of $\infty$, with local degree
$2(n_1-1)\deg U$, and of points with local degree one or two. This
fibre contains neither mark, because
$Q(0),Q(a)\in\eta_e(\{0,\infty\})=\{0,\infty\}$, whereas $Q(\infty)=1$.
Moreover the local degrees one and two divide the even number
$2(n_1-1)\deg U$, and they are less than the order five of $h_a$ at
$\infty$. Thus Proposition~\ref{marks} applies to $Q$ and $h_a$ with
the marks $0,a$, and so does Lemma~\ref{comparison}, since
$Q=(\eta_e\circ\Psi\circ U_1)\circ F$, where $F$ is monic of degree
$n\geq2$ and the coefficient $-\Tr(a)$ of $t^{n-1}$ is nonzero. This is
why we asked for nonzero trace in Lemma~\ref{small}. The same holds for
every conjugate $\sigma(a)$ in place of $a$, since
$Q(\sigma(a))=\sigma(Q(a))$.

For each conjugate $b$ of $a$ let $(X_b,\beta_b)$ be the regular
covering of $f_b=Q(b\,w)$. By \eqref{orders} its three orders are
distinct and at least four, so that $\beta_b$ is the quotient by
$\Aut X_b$, as in Section~\ref{tree}. For $\sigma\in\GQ$ we have
$f_a^\sigma=f_{\sigma(a)}$, since $Q$ and $w$ have rational
coefficients, and hence $X_a^\sigma\cong X_{\sigma(a)}$, as in the
proof of Proposition~\ref{distinct}. If $\sigma$ fixes $K$, then
$\sigma(a)=a$ and $X_a^\sigma\cong X_a$, and therefore
$M(X_a)\subset K$. Conversely, let $\sigma\in\GQ$ with
$X_a^\sigma\cong X_a$. An isomorphism $X_{\sigma(a)}\to X_a$ conjugates
the automorphism groups, so it induces an automorphism of $\PP^1$
between the quotients that preserves the three orders. As these are
distinct, it fixes $0,1,\infty$, and the two regular coverings are
isomorphic over the base. Lemma~\ref{comparison} gives then
$\sigma(a)=a$, so that $\sigma$ fixes $K=\Q(a)$, and we conclude that
$M(X_a)=K$.

Finally, $f_a$ has degree
$d=5e\deg\Psi\deg U\leq40\cdot n!\cdot\deg\Psi
\ll_n|D_K|^{n!\,n(n-1)/4}$, and as in the proof of
Proposition~\ref{quadratic} we have $\log g_{X_a}\leq d\log d$. Since
$|D_K|\geq3$, $\log d\ll_n\log(2|D_K|)$, and the bound follows.
\end{proof}
\begin{remark}
Let us point out a limitation inherent in this construction. If a
prime $p>5$ ramifies in $K$, it must divide
$|G|=|A_5\wr\Mon(Q)|=60^m|\Mon(Q)|$, where $m=\deg Q$, by the proof of
Proposition~\ref{ramified}, and hence $m\geq p$, since
$\Mon(Q)\subset\mathfrak S_m$. As $\Mon(Q)$ is transitive, we have
$|\Mon(Q)|\geq m$, and Hurwitz's bound gives
\[
                     g_X-1\geq m\cdot60^m/84 .
\]
In particular $\log g_X\gg p$, and this applies equally to the
quadratic construction of Proposition~\ref{quadratic}. For
$K=\Q(\sqrt p)$ with $p\equiv1\bmod4$ we have $|D_K|=p$, so that the
lower and upper bounds for $\log g_X$ in the quadratic construction
differ by at most a logarithmic factor. Of course this lower bound
concerns only the curves produced by our construction. For $\qp(K)$
itself, Proposition~\ref{ramified} gives only $\qp(K)\geq p-1$, so
$\log\qp(K)$ may well be much smaller than $p$.
\end{remark}

\section{Some questions}

We close with some questions suggested by the results above.

\begin{enumerate}
\item Proposition~\ref{fourteen} bounds the degree of the field of
moduli of a regular dessin, and hence that of a quasiplatonic curve,
linearly in the genus. Its proof shows that the estimate $14(g-1)$ is needed
only for type $(2,3,7)$, all other types giving at most
$12(g-1)$. Can the degree grow linearly with the genus?
What are the best constants, for dessins and for curves?

\item For fixed $n$, is $\qp(K)$ bounded by a polynomial in $|D_K|$?
The curves constructed in Section~\ref{genus} cannot give such a bound:
by the Remark at the end of Section~\ref{genus}, for $K=\Q(\sqrt p)$
with $p>5$ and $p\equiv1\bmod4$
their genus grows at least exponentially in $p=|D_K|$. A positive answer would
therefore require a different construction.

\item Even for quadratic fields, how does $\qp(K)$ compare with the
least genus of the regular covering of a tree as in Theorem~A?

\item For a concrete case, what is $\qp(\Q(\sqrt[3]{2}))$? The
classification in \cite[\S4]{CJSW} and the example in
\cite[\S2.3]{HC} give $19\leq\qp(\Q(\sqrt[3]{2}))\leq61$.
\end{enumerate}

\subsection*{Acknowledgements}
This work was partially supported by the Severo Ochoa Programme for
Centres of Excellence in R\&D (CEX2023-001347-S), funded by
MCIN/\allowbreak AEI/\allowbreak 10.13039/\allowbreak 501100011033,
Spain, and by the project ``Extremos de estructuras geom\'etricas en
superficies hiperb\'olicas de tipo finito'' (UAM Avanza 2026,
ref.~2026/00263/001), funded by the Universidad Aut\'onoma de Madrid.

\subsection*{Methodology}
OpenAI's ChatGPT and Codex and Anthropic's Claude were used in
exploring mathematical ideas, developing proofs, checking computations and references, preparing
the manuscript and its figures, and reviewing successive drafts.
The author has carefully reviewed the mathematical arguments and takes
full responsibility for the contents of the paper.


\begin{thebibliography}{99}
\bibitem{Be} S. Beckmann, \emph{Ramified primes in the field of
moduli of branched coverings of curves}, J. Algebra \textbf{125}
(1989), 236--255.
\href{https://doi.org/10.1016/0021-8693(89)90303-7}{doi:10.1016/0021-8693(89)90303-7}.

\bibitem{Bel} G. V. Belyi, \emph{On Galois extensions of a maximal
cyclotomic field}, Izv. Akad. Nauk SSSR Ser. Mat. \textbf{43}
(1979), 269--276.

\bibitem{Bu} F. Buonerba, \emph{Belyi maps with bounded ramification and universal curves}, \href{https://arxiv.org/abs/2612.27302v1}{arXiv:2612.27302v1}.

\bibitem{CJSW} M. D. E. Conder, G. A. Jones, M. Streit and
J. Wolfart, \emph{Galois actions on regular dessins of small genera},
Rev. Mat. Iberoam. \textbf{29} (2013), 163--181.
\href{https://doi.org/10.4171/RMI/717}{doi:10.4171/RMI/717}.

\bibitem{CH} K. Coombes and D. Harbater, \emph{Hurwitz families and
arithmetic Galois groups}, Duke Math. J. \textbf{52} (1985), 821--839.

\bibitem{DKU} N. Daire, F. Kato and Y. Uchino, \emph{Regular dessins
with moduli fields of the form $\Q(\zeta_p,\sqrt[p]{q})$},
Ars Math. Contemp. \textbf{24} (2024), 273--292.
\href{https://doi.org/10.26493/1855-3974.2764.fe5}{doi:10.26493/1855-3974.2764.fe5}.

\bibitem{EP} D. Easdown and C. E. Praeger, \emph{On minimal faithful permutation representations of finite groups}, Bull. Austral. Math. Soc. \textbf{38} (1988), 207--220.

\bibitem{G} E. Girondo, \emph{Multiply quasiplatonic Riemann surfaces},
Experiment. Math. \textbf{12} (2003), 463--475.

\bibitem{BL} E. Girondo and G. Gonz\'alez-Diez, \emph{A note on the
action of the absolute Galois group on dessins}, Bull. Lond. Math.
Soc. \textbf{39} (2007), 721--723.

\bibitem{GG} E. Girondo and G. Gonz\'alez-Diez, \emph{Introduction to
Compact Riemann Surfaces and Dessins d'Enfants}, London Math. Soc.
Student Texts \textbf{79}, Cambridge University Press, 2012.

\bibitem{GJ} G. Gonz\'alez-Diez and A. Jaikin-Zapirain,
\emph{The absolute Galois group acts faithfully on regular dessins
and on Beauville surfaces}, Proc. Lond. Math. Soc. (3)
\textbf{111} (2015), 775--796.
\href{https://matematicas.uam.es/~andrei.jaikin/preprints/galoisactionshort.pdf}{Short version}
and \href{https://matematicas.uam.es/~andrei.jaikin/preprints/galoisactionlong.pdf}{long version}.

\bibitem{HC} M. Herrad\'on Cueto, \emph{An explicit quasiplatonic
curve with non-abelian moduli field},
Rev. Mat. Complut. \textbf{29} (2016), 725--739.
\href{https://doi.org/10.1007/s13163-016-0196-z}{doi:10.1007/s13163-016-0196-z}.

\bibitem{HQ} R. A. Hidalgo and S. Quispe, \emph{Regular dessins
d'enfants with field of moduli $\Q(\sqrt[p]{2})$},
Ars Math. Contemp. \textbf{13} (2017), 323--330.
\href{https://doi.org/10.26493/1855-3974.1202.9c1}{doi:10.26493/1855-3974.1202.9c1}.

\bibitem{JSW} G. A. Jones, M. Streit and J. Wolfart, \emph{Wilson's map operations on regular dessins and cyclotomic fields of definition}, Proc. Lond. Math. Soc. (3) \textbf{100} (2010), 510--532.

\bibitem{JW} G. A. Jones and J. Wolfart, \emph{Dessins d'Enfants on
Riemann Surfaces}, Springer Monographs in Mathematics, Springer, 2016.

\bibitem{KNR} J. K\"onig, D. Neftin and S. Rosenberg, \emph{Polynomial compositions with large monodromy groups and applications to arithmetic dynamics}, \href{https://arxiv.org/abs/2401.17872v2}{arXiv:2401.17872v2}.

\bibitem{LZ} S. K. Lando and A. K. Zvonkin, \emph{Graphs on Surfaces
and Their Applications}, Encyclopaedia Math. Sci. \textbf{141},
Springer, 2004.

\bibitem{L} R. Li\c{t}canu, \emph{Propri\'et\'es du degr\'e des
morphismes de Belyi}, Monatsh. Math. \textbf{142} (2004), 327--340.
\href{https://doi.org/10.1007/s00605-003-0142-2}{doi:10.1007/s00605-003-0142-2}.

\bibitem{SZ} G. B. Shabat and A. Zvonkin, \emph{Plane trees and
algebraic numbers}, in \emph{Jerusalem Combinatorics '93}, Contemp.
Math. \textbf{178}, Amer. Math. Soc., Providence, RI, 1994, 233--275.

\bibitem{Si} D. Singerman, \emph{Finitely maximal Fuchsian groups}, J. London Math. Soc. (2) \textbf{6} (1972), 29--38.

\bibitem{SW} M. Streit and J. Wolfart, \emph{Cyclic projective planes
and Wada dessins}, Doc. Math. \textbf{6} (2001), 37--66.

\bibitem{We} A. Weil, \emph{The field of definition of a variety},
Amer. J. Math. \textbf{78} (1956), 509--524.

\bibitem{W} J. Wolfart, \emph{ABC for polynomials, dessins d'enfants
and uniformization -- a survey}, in \emph{Elementare und analytische
Zahlentheorie}, Franz Steiner, Stuttgart, 2006, 313--345.

\bibitem{Z} L. Zapponi, \emph{On the Belyi degree of a number
field}, \href{https://arxiv.org/abs/math/0611135}{arXiv:math/0611135}.

\end{thebibliography}
\end{document}